\documentclass[11pt,reqno]{amsart}
\usepackage[T1]{fontenc}
\usepackage[utf8]{inputenc}
\usepackage{newtxtext,newtxmath}
\usepackage[a4paper,left=27mm,right=27mm,top=25mm,bottom=25mm]{geometry}
\usepackage{mathtools,booktabs,microtype}
\usepackage[shortlabels]{enumitem}
\usepackage{tikz}
\usetikzlibrary{arrows.meta}
\usepackage{float}
\definecolor{inkblue}{RGB}{21,74,135}
\definecolor{inkred}{RGB}{144,46,36}
\usepackage[colorlinks=true,linkcolor=inkblue,citecolor=inkred,urlcolor=inkblue,
 pdftitle={On Planchon's conjecture for the Schrodinger equation in four dimensions}]{hyperref}
\setlist{topsep=4pt,itemsep=2pt,parsep=0pt}
\allowdisplaybreaks[2]
\newtheorem{theorem}{Theorem}[section]
\newtheorem{lemma}[theorem]{Lemma}
\newtheorem{conjecture}{Conjecture}
\newtheorem{proposition}[theorem]{Proposition}
\newtheorem{corollary}[theorem]{Corollary}
\theoremstyle{remark}
\newtheorem{remark}[theorem]{Remark}
\numberwithin{equation}{section}
\newcommand{\R}{\mathbb R}
\newcommand{\Z}{\mathbb Z}

\DeclareMathOperator{\supp}{supp}
\DeclareMathOperator{\dist}{dist}
\DeclareMathOperator{\ch}{ch}
\newcommand{\E}{\mathcal E}
\newcommand{\LL}{\mathcal L}
\newcommand{\ind}{\mathbf 1}
\newcommand{\pness}{p_{\mathrm{ness}}}
\title[Planchon's conjecture in four dimensions]{Sharp time-space mixed norm of 
Schr\"odinger equation in $\mathbb{R}^{4}$}
\date{}
\thanks{Research draft.}
\subjclass[2020]{35Q41, 42B25, 42B37}
\author{Yongrui Tang}
\address{Department of Mathematics, Northeastern University, Shenyang 110004, China}
\email{yongruit@163.com}
\keywords{Schr\"odinger equation, reversed space--time estimates, weighted restriction, polynomial partitioning}
\begin{document}
\begin{abstract}
We investigate Strichartz estimates with sharp regularity for time-space  norms of free Schrödinger operator. For $18/7<p\leq\infty$
and $1\leq q\leq\infty$, we prove that
$$
 \|e^{it\Delta}f\|_{L_x^p(\R^4;L_t^q(\R))}
 \lesssim_{p,q}\|f\|_{\dot H^{2-4/p-2/q}(\R^4)}
$$
holds if and only if
$$
 q\geq2,\qquad \frac5p+\frac1q\leq2,\qquad (p,q)\ne(\infty,\infty).
$$
At the endpoint $(p,q)=(18/7,18)$, we prove that
$$
\|e^{it\Delta}f\|_{L_x^{18/7}(\R^4;L_t^{18}([0,R]))}
\lesssim_\epsilon R^\epsilon\|f\|_2
$$
for every $\epsilon>0$ and $R\geq1$, provided that
$\supp\widehat f\subset B^4(0,1)$.
We first prove a weighted restriction estimate for the paraboloid
in $\R^5$ by polynomial partitioning and weighted decoupling.
For $p>18/7$ a bilinear estimate yields the additional decay
needed to sum over time scales.
\end{abstract}
\maketitle

\section{Introduction}

The solution to the free Schr\"odinger equation
$$
\left\{\begin{array}{ll}
	i\partial_tu+\Delta u=0,&(x,t)\in\mathbb{R}^2\times\mathbb{R},\\
	u(x,0)=f(x),&x\in\mathbb{R}^2,
\end{array}\right.
$$
is given by
$$
u(x,t)=e^{it\Delta}f(x)
=\frac{1}{(2\pi)^2}\int_{\mathbb{R}^2}
e^{i(x\cdot\xi-t|\xi|^2)}\mathcal{F}_x(f)(\xi)d\xi.
$$
Planchon \cite{P2002} investigated time--space estimates in connection with a classical nonlinear Schr\"odinger equation in $\mathbb{R}^{2}$ and  asked whether the following is true: 
\begin{conjecture}Let $p\in (\frac{2(n+1)}{n},\infty]$, $q\in [2,\infty)$ and $\frac{n+1}{p}+\frac{1}{q}\leq \frac{n}{2}$.  There holds
	\begin{equation}\label{eq-1}
		\|e^{it\Delta}f\|_{L_x^p(\R^n;L_t^q(\R))}:=\left( \int_{\mathbb{R}^{n}}\left(\int_{\mathbb{R}} \left| e^{it\Delta}f(x)\right|^{q}dt \right)^{p/q} dx\right) ^{1/p}
		\lesssim_{p,q}\|f\|_{\dot H^{s(p,q)}(\R^n)}.
	\end{equation}
	where $s(p,q)=n(\frac{1}{2}-\frac{1}{p})-2/q$. 
\end{conjecture}
Following the above Schrödinger maximal estimate with the counterexamples of Du, Kim, Wang and Zhang \cite{DKWZ2020}, we obtain an additional restriction on $p$ in Planchon's conjecture. For $\supp\widehat f\subset\{\xi:1/2\leq|\xi|\leq2\}$, the
Bernstein's inequality  gives
\begin{equation}\label{eq-2}
 \left\|\sup_{t\in\R}|e^{it\Delta}f|\right\|_{L^p(\mathbb{R}^4)}\lesssim_q\|e^{it\Delta}f\|_{L_x^p(\mathbb{R}^4;L_t^q(\mathbb{R}))}\lesssim_{p,q}\|f\|_{\dot H^s(\mathbb R^4)}\lesssim_{p,q}\|f\|_{L^2(\mathbb R^4)}.
\end{equation}
Thus, for $n=4$, one of the necessary conditions for $(\refeq{eq-1})$ to hold is that
\begin{equation}\label{eq-3}
 p\geq p_{ness}:=\max_{1\leq m\leq n}
 \left(2+\frac{n}{3+m+n/m}\right).
\end{equation}
In particular, $p_{ness}=\frac{18}{7}$ for $n=4$. 

In this paper, we establish the sharp reversed space--time estimates for the Schr\"odinger equation in $\mathbb{R}^4$.
\begin{theorem}\label{th-1}
Let $\frac{18}{7}<p$, $q\in [2,\infty)$ and $\frac{5}{p}+\frac{1}{q}\leq 2$.  There holds
\begin{equation}\label{eq-4}
 \|e^{it\Delta}f\|_{L_x^p(\R^4;L_t^q(\R))}
 \lesssim_{p,q}\|f\|_{\dot H^{2-4/p-2/q}(\R^4)}.
\end{equation}
\end{theorem}

\begin{figure}[htb]
\centering
\begin{tikzpicture}[x=25.5cm,y=9.4cm,font=\small,
 axis/.style={line width=.58pt,-{Latex[length=1.8mm]}},
 guide/.style={densely dashed,black!55,line width=.42pt}]
 \coordinate (A) at (.3,.5);
 \coordinate (B) at ({7/18},{1/18});
 \coordinate (C) at ({7/18},0);
 \fill[inkblue!10] (0,0)--(0,.5)--(A)--(B)--(C)--cycle;
 \draw[guide] (.3,0)--(A) (0,{1/18})--(B);
 \draw[axis] (0,0)--(.454,0) node[right] {$1/p$};
 \draw[axis] (0,0)--(0,.56) node[above] {$1/q$};
 \draw[inkblue,line width=.95pt] (0,.5)--(A)--(B);
 \draw[inkred,line width=1pt,densely dashed] (B)--(C);
 \draw (0,.5)--(-.003,.5) node[left] {$1/2$};
 \draw (0,{1/18})--(-.003,{1/18}) node[left] {$1/18$};
 \draw (.3,0)--(.3,-.008) node[below] {$3/10$};
 \draw (C)--({7/18},-.008) node[below] {$7/18$};
 \fill (A) circle[radius=1.6pt] (0,.5) circle[radius=1.5pt];
 \draw[fill=white] (B) circle[radius=1.8pt] (C) circle[radius=1.8pt]
     (0,0) circle[radius=1.8pt];
 \node[below left] at (0,0) {$0$};
 \node at (.15,.26) {Theorem~\ref{th-1}};
 \node[above] at (.3,.506) {$(10/3,2)$};
 \node[anchor=east] at (.364,.107) {$(18/7,18)$};
 \draw[thin] (.365,.104)--(.385,.064);
 \node[rotate=-61.5,above] at (.344,.288) {$5/p+1/q=2$};
\end{tikzpicture}
\caption{The range of Theorem \ref{th-1} in reciprocal coordinates.
The labeled pairs are $(p,q)$. The dashed segment is left open, including its endpoints. The origin is excluded.}
\label{fig-1}
\end{figure}
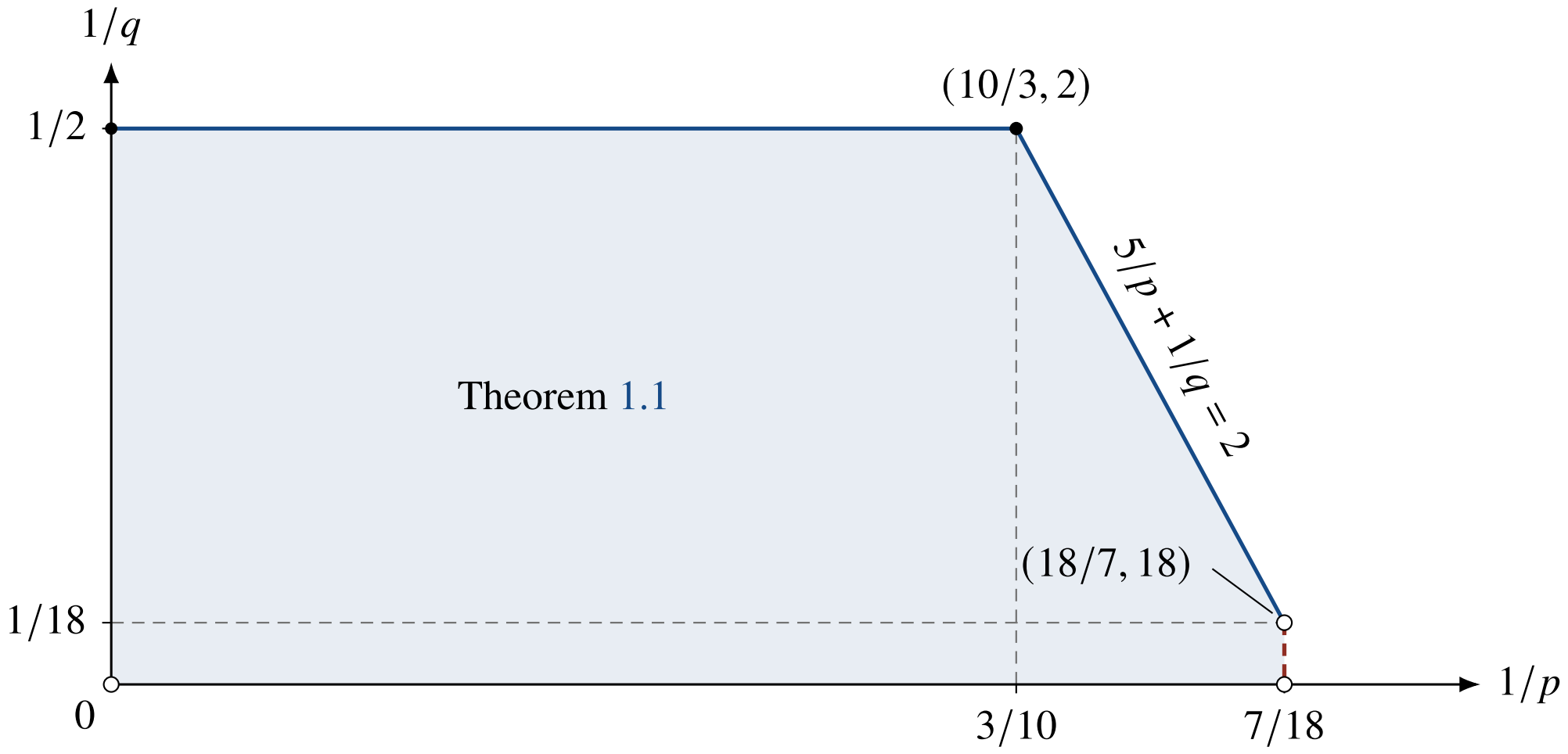

In particular, on the critical line we have
\begin{equation}\label{eq-5}
 \|e^{it\Delta}f\|_{L_x^p(\R^4;L_t^q(\R))}
 \lesssim_p\|f\|_{\dot H^{1/p-1/q}(\R^4)},\qquad
 \frac{18}7<p\leq\frac{10}3,\quad \frac5p+\frac1q=2.
\end{equation}
The critical line meets $p=\pness$ at $(18/7,18)$, where $s=1/3$.
Theorem~\ref{th-1} leaves open the segment $p=18/7$,
$18\leq q\leq\infty$. See Figure~\ref{fig-1}.

Unlike the classical Strichartz eatimates of the Schrödinger equation, the time-space norm is generally not invariant under time-dependent spatial translations. For  $n\geq 2$, the critical line of  is $$(n+1)/p+1/q=n/2.$$
The estimate at $(2(n+1)/(n-1),2)$ for $n\geq2$ follows from Plancherel's theorem in time and the Stein--Tomas theorem on the sphere, as in Vega \cite{V1988}. Combining Planchon's argument with Tao's bilinear restriction estimate \cite{Tao2003} gives the strict inequality range for $p>2(n+3)/(n+1)$ and
$2\leq q<\infty$. Lee, Rogers and Vargas \cite{LRV2011} obtained the corresponding estimates on the critical line.

For $n=2$, Rogers \cite{R2009} proved the mixed time-space estimate for $p>16/5$ and $3/p+1/q<1$. Lee, Rogers and Vargas \cite{LRV2011} included equality for the same range of $p$. Cho, Koh and Lee \cite[Theorem 1.2]{CKL2022} showed that a local estimate at $(p_0,q_0)$ with an arbitrarily small loss of derivatives implies a global estimate at the scaling index for $2\leq p_0<p<\infty$ and $2\leq q_0<q<\infty$. Together with the estimate at $q=2$, this gives the full range $3/p+1/q<1$ for finite $p,q\geq2$. Increasing both exponents takes us off the critical line. Li, Miao and Yu \cite[Theorem 1.6]{LMY2024} treated the line by proving maximal estimates for data supported in translated frequency balls. They obtained the full range of finite exponents in dimension two and improved the critical estimates for $n\geq3$.

Rogers \cite{R2008} studied the passage from local to global estimates in space on a bounded time interval. Rogers and Seeger \cite{RS2010} obtained endpoint estimates for data in $L^p$ Sobolev spaces. Lee, Rogers and Seeger \cite{LRS2013} related mixed norm inequalities on a finite time interval to adjoint restriction estimates.An, Li and Wang \cite[Theorem 1.1]{ALW} established the sharp time-space Strichartz estimates for the three-dimensional Schr\"odinger equation.

For $n=4$, on the critical line $5/p+1/q=2$, Lee, Rogers and Vargas \cite{LRV2011} and Li, Miao and Yu \cite{LMY2024} obtained the ranges $p>14/5$ and $p>710/261$, respectively. Combining the weighted restriction estimate of Du and Li \cite{DL2025} with the argument of Li, Miao and Yu \cite{LMY2024}, Chen and Tang \cite[Lemma 2.6]{CTn} obtained an estimate which, by Littlewood--Paley theory, further extends the range to $p>386/145$.

Following Du and Li \cite{DL2025}, we reduce the proof of Theorem~\ref{th-1} to a weighted restriction estimate. To keep track of the length of the time sets on which the solution is large, we impose an additional condition on the measure of unit balls, as in An, Li and Wang \cite{ALW}.

Let $B^N(y,r)$ denote the ball of radius $r$ centered at $y$ in $\R^N$. For $g\in L^2(\R^4)$ with bounded support, we define the Fourier extension operator for the paraboloid by
\begin{equation}\label{eq-6}
	Eg(x,t)=\int_{\R^4}e^{i(x\cdot\xi+t|\xi|^2)}g(\xi)\,d\xi, \qquad (x,t)\in\R^5.
\end{equation}
We have the following weighted restriction estimate.

\begin{theorem}\label{th-2}
	Let $R,T\geq1$ and let $\nu$ be a positive Borel measure on $\R^5$ satisfying
	\begin{equation}\label{eq-7}
		\nu(B^5(z,r))\lesssim r^4,\ 1\leq r\leq R^{1/2}, \text{ and }\nu(B^5(z,1))\lesssim T^{-1}
	\end{equation}
	for all $z\in\R^5$. Then for every $\epsilon>0$ and every $g\in L^2(\R^4)$ with $\supp g\subset B^4(0,1)$, we have
	\begin{equation}\label{eq-8}
		\|Eg\|_{L^{18/7}(\R^4\times[0,R],d\nu)}
		\lesssim_\epsilon R^\epsilon T^{-1/18}\|g\|_2.
	\end{equation}
\end{theorem}

The implicit constant can depend on $C$. The same proof applies on any fixed bounded frequency set, with a constant depending on its diameter and distance from the origin. Translation in time multiplies the datum by a unimodular function and translates the measure. The estimate is therefore uniform over intervals of length $R$.

\begin{corollary}\label{cor-1}
If $R\geq1$ and $\supp\widehat f\subset B^4(0,1)$, then
for every $\epsilon>0$,
\begin{equation}\label{eq-9}
 \left(\int_{\R^4}\left(\int_0^R |e^{it\Delta}f(x)|^{18}\,dt
                  \right)^{1/7}dx\right)^{7/18}
 \lesssim_\epsilon R^\epsilon\|f\|_2 .
\end{equation}
\end{corollary}

The additional condition on the measure of unit balls allows us
to recover the time norm in \eqref{eq-9}. Indeed, for each $x$ and $1\leq T<R$, define a measurable
set $A_T(x)\subset[0,R]$ such that $|A_T(x)|=T$ and
$$\underset{t\in A_T(x)}{\operatorname{ess\,inf}} |e^{it\Delta}f(x)| \geq \underset{t\in[0,R]\setminus A_T(x)}{\operatorname{ess\,sup}}
|e^{it\Delta}f(x)|.$$
Then the measure
\begin{equation}\label{eq-10}
 d\nu_T(x,t)=T^{-1}\ind_{A_T(x)}(t)\,dt\,dx
\end{equation}
satisfies \eqref{eq-7}.  Following
\cite[Remark 1.2]{ALW}, take $R=T^2$ and let
$$ g(\xi)=T^2\varphi(T(\xi-\xi_0)),$$
where $|\xi_0|=1/2$ and $\varphi$ is a nonnegative smooth function supported in $B^4(0,1/4)$ with $\|\varepsilon\|_{1}$.
Then $\|g\|_2\sim1$ and $|Eg(x,t)|\gtrsim T^{-2}$ on the tube
\[
\mathcal{T}=\{(x,t):0\leq t\leq cT^2,\ |x+2t\xi_0|\leq cT\},
\]
provided that $c>0$ is sufficiently small. Since each vertical
line intersects $\mathcal{T}$ in an interval of length $O(T)$,
the measure $d\nu=T^{-1}\ind_{\mathcal{T}}\,dx\,dt$ satisfies
\eqref{eq-7}. Hence
\[
\|Eg\|_{L^{18/7}(d\nu)}
\gtrsim T^{-2}\nu(\mathcal{T})^{7/18}
\sim T^{-1/18}.
\]

The proof of Theorem~\ref{th-2} relies on polynomial
partitioning and weighted decoupling. Following An, Li and
Wang \cite{ALW}, we decompose the solution into wave packets
of radius $H=R^{1/2}$ and length $R$. A key ingredient is the
$L^{12/5}$ estimate \eqref{eq-30} for wave packets whose
frequencies are concentrated near an affine two-plane.
Combining this estimate with the $L^3$ estimate
\eqref{eq-29} by Proposition~\ref{prop-2} and H\"older's
inequality, we obtain the desired decay
\[
\left(H^{1/6}T^{-1/12}\right)^{2/3}
\left(H^{-1/3}\right)^{1/3}=T^{-1/18}.
\]

To prove Theorem~\ref{th-1}, we first remove the $R^\epsilon$
loss in \eqref{eq-8} at the expense of increasing the spatial
exponent slightly. By interpolating the resulting estimate
with Tao's bilinear restriction estimate \cite{Tao2003},
we obtain an additional decay in $T$ for waves with separated
frequencies, which allows us to sum over both frequency and
time scales. Unlike the three-dimensional case treated in
\cite{ALW}, this argument does not yield the additional decay
at the endpoint $(18/7,18)$.

Section~\ref{sec-2} proves Theorem~\ref{th-1} and
Corollary~\ref{cor-1} assuming Theorem~\ref{th-2}. In
Section~\ref{sec-3} we establish the estimates for the two families
of tangent packets. Section~\ref{sec-4} completes the proof of
Theorem~\ref{th-2} by polynomial partitioning.

We define $\dot H^s(\R^4)$ as the completion of the Schwartz
functions whose Fourier transforms have compact support away from
the origin in the norm
$$
 \|f\|_{\dot H^s(\R^4)}
 =\frac1{(2\pi)^2}\left(\int_{\R^4}|\xi|^{2s}|\widehat f(\xi)|^2\,d\xi\right)^{1/2}.
$$
Throughout the paper $A\lesssim B$ means $A\leq CB$ for a constant
independent of the scales. Dependence on a parameter such as $\epsilon$
is indicated by a subscript. We write $A\sim B$ if both $A\lesssim B$
and $B\lesssim A$.

\section{Proof of Theorem \ref{th-1}}\label{sec-2}
Define $P:=18/7$ and $\alpha=1/18$. Following An, Li and Wang \cite[Section 2]{ALW}, we first decompose each vertical line according to the size of the solution.

Let $I$ be a bounded time interval, $U\subset\R^4$ a measurable
set and $F=\ind_{U\times I}Eg$. For $x\in U$, let $F_x^*$ denote the decreasing rearrangement
of $|F(x,\cdot)|$, given by
$$
F_x^*(s):=\inf\left\{\lambda\geq0:
\left|\left\{t\in I:|F(x,t)|>\lambda\right\}\right|
\leq s\right\},\qquad s\geq0.
$$
For $T=2^{j}$ with $j\in\Z$ and $T<|I|$, choose $A_T(x)$ for
$x\in U$ as in the introduction, using $|F(x,\cdot)|$ on $I$
and taking earlier times in case of equality.
For the measure $\nu_T$ in \eqref{eq-10} we have, for all $\rho>0$,
\begin{equation}\label{eq-11}
 \nu_T(B^5(z,\rho))\lesssim \rho^4\min\{1,\rho/T\}.
\end{equation}
For $1\leq p\leq q<\infty$, by monotonicity of $F_x^*$, we have 
\begin{align*}
 \left(\int_I |F(x,t)|^q\,dt\right)^{p/q}
 \leq\left(\sum_{\substack{j\in\Z\\ 2^{j}<|I|}}
                  2^{j} F_x^*(2^{j})^q\right)^{p/q}
 \leq \sum_{\substack{j\in\Z\\ 2^{j}<|I|}} 2^{j(p/q-1)}
                  \int_{A_{2^{j}}(x)} |Eg(x,t)|^p\,dt .
\end{align*}
Thus, for mixed time-space norm of $F$, we can deduce 
\begin{equation}\label{eq-12}
\int_{\mathbb{R}^{4}}\left(\int_{\mathbb{R}} |F(x,t)|^{q} dt \right)^{p/q} dx\lesssim \sum_{\substack{j\in\Z\\ 2^{j}<|I|}}
          2^{jp/q}\int_{\R^5}|Eg(z)|^p\,d\nu_{2^{j}}(z).
\end{equation}

\begin{proof}[Proof of Corollary \ref{cor-1}]
Set $I=[0,R]$, $U=\R^4$ and $g=\widehat f$.
By \eqref{eq-11}, Theorem~\ref{th-2} applies with
$\max(1,T)$ in place of $T$. Taking $(p,q)=(P,18)$ in
\eqref{eq-12}, we obtain
$$
 \|e^{it\Delta}f\|_{L_x^P(\R^4;L_t^{18}([0,R]))}^P
 \lesssim_{\epsilon} R^{\epsilon}\|f\|_2^P
 \left(\sum_{\substack{j\in\Z\\ j<0}}2^{j/7}
       +\sum_{\substack{j\in\Z\\ 1\leq 2^{j}<R}}1\right),
$$
which proves
\eqref{eq-9}.
\end{proof}

To remove the factor $R^\epsilon$ in \eqref{eq-8}, we require the
first bound in \eqref{eq-7} for every $r\geq1$. We make this
assumption in Lemmas~\ref{le-1} and~\ref{le-2}.

\begin{lemma}\label{le-1}
Let $g\in L^2(\R^4)$ satisfy
\[
 \supp g\subset Q_0\subset\R^4,
\]
where $Q_0$ is a fixed bounded frequency cube.
If $\nu$ also satisfies the unit ball bound in \eqref{eq-7} for
some $T\geq1$, then for every $P<p_1<\infty$ we have
\begin{equation}\label{eq-14}
 \|Eg\|_{L^{p_1}(\R^5,d\nu)}
 \lesssim_{p_1} T^{-P\alpha/p_1}\|g\|_2.
\end{equation}
\end{lemma}
\begin{proof}
Without loss of generality, assume $\|g\|_2=1$. Let $0<\lambda\leq1$ and $X$ be a bounded Borel subset of $\{|Eg|\geq\lambda\}$. Define $A=\nu(X)$
and \[
a(x,t)=
\begin{cases}
	\displaystyle\frac{Eg(x,t)}{|Eg(x,t)|},&(x,t)\in X,\\[6pt]
	0,&(x,t)\notin X.
\end{cases}
\] Take a smooth compactly supported $\chi=1$ on $Q_{0}$ and
$\mathcal T g=E(\chi g)$. The adjoint operator $\mathcal T^*$ is given by
$$\mathcal T^*(a\,d\nu)(\xi)=\overline{\chi(\xi)}\int_{\R^5}e^{-i(x\cdot\xi+t|\xi|^2)}a(x,t)\,d\nu(x,t).$$
By Cauchy--Schwarz, we get
\begin{equation}\label{eq-15}
 \lambda^2A^2\leq\|\mathcal T^*(a\,d\nu)\|_2^2
 =\int_X\int_X K(z-z')\overline{a(z)}a(z')\,d\nu(z')\,d\nu(z),
\end{equation}
where $K=E(|\chi|^2)$. The bound
$|K(z)|\lesssim (1+|z|)^{-2}$ follows from stationary phase in
four variables when $|x|\leq C|t|$ and integration by parts when
$|x|>C|t|$.

Let $S=C_1\lambda^{-1}$ and write
\[
\R^5=\bigcup_{k\in\Z^5}Q_k,\qquad
Q_k=Sk+[0,S)^5,
\]
where the cubes $Q_k$ are disjoint and
have side length $S$. For $\overline{Q_k}\cap\overline{Q_{k'}}=\varnothing$, we can deduce 
$$
\dist(Q_k,Q_{k'})\geq S=C_1\lambda^{-1},$$
which implies
$$
\sup_{\substack{z\in Q_k\\z'\in Q_{k'}}}|K(z-z')|\lesssim S^{-2}\lesssim \lambda^2.$$
Choosing $C_1$ sufficiently large, we see that the total contribution
of these pairs to \eqref{eq-15} is bounded in absolute value by
$\lambda^2 A^2/2$. It remains to consider the pairs
$(Q_k,Q_{k'})$ satisfying
\[
 \overline{Q_k}\cap\overline{Q_{k'}}\neq\varnothing.
\]
By the Cauchy--Schwarz inequality, we have
$$\lambda^2 A^2\lesssim  \sum_{\substack{k,k'\in\Z^5\\
\overline{Q_k}\cap\overline{Q_{k'}}\neq\varnothing}}\|\mathcal T^*(\ind_{Q_k}a\,d\nu)\|_2 \|\mathcal T^*(\ind_{Q_{k'}}a\,d\nu)\|_2.$$
For every $\eta>0$, by duality and Theorem~\ref{th-2}
on a time interval of length $S$, we obtain
\[
 \|\mathcal T^*(\ind_{Q_k}a\,d\nu)\|_2
 \lesssim_\eta S^\eta T^{-\alpha}
 \nu(X\cap Q_k)^{1-1/P}.
\]
Since
\[
 \#\{k'\in\Z^5:
 \overline{Q_k}\cap\overline{Q_{k'}}\neq\varnothing\}
 \leq 3^5
\]
for each $k\in\Z^5$, it follows from $2ab\leq a^2+b^2$
that
\begin{align*}
 \lambda^2 A^2
 &\lesssim_\eta S^{2\eta}T^{-2\alpha}
 \sum_{k\in\Z^5}\nu(X\cap Q_k)^{2-2/P}\\
 &\lesssim_\eta S^{2\eta}T^{-2\alpha}A^{2-2/P},
\end{align*}
where the last inequality follows from $2-2/P>1$
and the pairwise disjointness of the cubes $Q_k$.
Divide by $A^{2-2/P}$
if $A>0$ and then exhaust the level set by bounded sets. It follows
that
$$
 \nu\{|Eg|\geq\lambda\}
 \lesssim_\eta T^{-P\alpha}\lambda^{-P(1+\eta)} .
$$
Since $\|Eg\|_\infty\lesssim1$, the part $\lambda>1$ is controlled
by the bound at $\lambda=1$. Choose $\eta>0$ such that
$P(1+\eta)<p_1$ and integrate the distribution function against
$p_1\lambda^{p_1-1}\,d\lambda$. This proves \eqref{eq-14}.
\end{proof}

For separated frequencies we can improve the decay in $T$ by
interpolating \eqref{eq-14} with the bilinear restriction estimate.
Write $B(F_1,F_2)=\min(|F_1|,|F_2|)$. In the next lemma we assume
in addition that for some $S>0$,
\begin{equation}\label{eq-16}
 d\nu(z)=w(z)\,dz,\qquad 0\leq w(z)\leq S^{-1}
 \quad\text{for a.e. }z\in\R^5.
\end{equation}

\begin{lemma}\label{le-2}
Let $P<p<3$ and $1/q=2-5/p$. There exists $\beta>1/q$ such that
whenever $g_1,g_2$ have supports in a fixed bounded cube separated
by a fixed positive distance, we have
\begin{equation}\label{eq-17}
 \|B(Eg_1,Eg_2)\|_{L^p(d\nu)}
 \lesssim_p \max(1,S)^{-\beta}\max_{i=1,2}\|g_i\|_2 .
\end{equation}
The implicit constant is uniform for a fixed growth constant in
\eqref{eq-7}.
\end{lemma}
\begin{proof}
By \eqref{eq-16} and the growth bound at $r=1$, we have
$\nu(B^5(z,1))\lesssim\min(1,S^{-1})$. Thus Lemma~\ref{le-1}
applies with $T=\max(1,S)$. For $S\leq1$ this proves \eqref{eq-17}
by taking $p_1=p$.
For $S>1$ fix $\max(p,14/5)<b<3$. Tao's bilinear restriction theorem
\cite[Corollary 1.3]{Tao2003} at $b/2>7/5$ gives
\begin{align*}
 \|B(Eg_1,Eg_2)\|_{L^b(d\nu)}
 &\leq S^{-1/b}\|Eg_1\,Eg_2\|_{L^{b/2}(\R^5)}^{1/2}\\
 &\lesssim_b S^{-1/b}\|g_1\|_2^{1/2}\|g_2\|_2^{1/2}.
\end{align*}
Take $P<p_1<p$ and put $1/p=(1-\theta)/p_1+\theta/b$.
Interpolating the last inequality with \eqref{eq-14} by H\"older's
inequality gives the exponent
$$
 \beta=(1-\theta)\frac{P\alpha}{p_1}+\frac\theta b,\qquad
 \beta-\frac1q=(1-\theta)\left(\frac{P\alpha+5}{p_1}-2\right)
                  +\theta\left(\frac6b-2\right).
$$
Since $P\alpha+5=2P$, the first term on the right tends to zero
as $p_1\downarrow P$. The second tends to a positive number since
$p>P$ and $b<3$. Choosing $p_1$ sufficiently close to $P$ proves
the lemma.
\end{proof}

We record a pointwise decomposition that will also be used for the
wave packets in Section~\ref{sec-3}. Subdivide a unit frequency cube
$I_0$ dyadically. Write $I\sim J$ if $I,J$ are in the same generation,
their closures are disjoint and their parents have intersecting
closures. Let $F_{I_0}=F$ and suppose that $F_I$ is the sum of the
fields associated to its children. At each point, let $S_j$ be the
largest sum of $|F_I|$ over generation $j$ cubes with a common point
in their closures. For every positive integer $j_0$,
\begin{equation}\label{eq-18}
 |F|\leq S_{j_0}+C\sum_{j=1}^{j_0}
 \max_{\substack{I\sim J\\\ell(I)=\ell(J)=2^{-j}}}
        B(F_I,F_J).
\end{equation}
Here $\ell(I)$ denotes the side length of $I$. Throughout the paper
we take the maximum over an empty set to be zero.
Indeed, among the children of a maximizing collection at the preceding
generation, those exceeding the maximum in \eqref{eq-18} must
have pairwise intersecting closures. Such cubes have a common point,
and the number of remaining children is bounded.
Summing the resulting bounds on $S_{j-1}-S_j$ gives \eqref{eq-18}.

For $p,q$ as in Lemma~\ref{le-2}, we have $2<p<q<\infty$.
We now use this lemma to prove the critical estimate
\begin{equation}\label{eq-19}
 \|Eg\|_{L_x^p(\R^4;L_t^q(\R))}\lesssim_p\|g\|_2
\end{equation}
for $g$ supported in a fixed cube of side length one. We give the
summation argument because a direct sum of the estimate with
$\beta=1/q$ would diverge.

Fix $R>1$ and denote the best constant on $[-R,R]^5$ by $C_R$.
It is finite by Cauchy--Schwarz. Take $U=[-R,R]^4$ and $I=[-R,R]$
in \eqref{eq-10} and \eqref{eq-12}.
For the remainder of the proof of \eqref{eq-19}, set $\nu_T=0$
for $T\geq 2R$.

Use the dyadic pairs $I\sim J$ in \eqref{eq-18}. Let
$g_I=\ind_I g$, $e_I=\|g_I\|_2$, and for each pair put
$e_{\min}=\min(e_I,e_J)$, $e_{\max}=\max(e_I,e_J)$.
At generation $j$ let $\rho=2^{-j}$ and $\xi_I$ be the center of $I$.
Under the map
$$
 \Phi(x,t)=(\rho(x+2t\xi_I),\rho^2t),\qquad
 \nu'=\rho^5\Phi_\#\nu_T ,
$$
the new functions $g'_I(\eta)=\rho^2g_I(\xi_I+\rho\eta)$ and
$g'_J(\eta)=\rho^2g_J(\xi_I+\rho\eta)$ have the original $L^2$
norms. Their supports have fixed separation and bounded diameter.
The absolute value of $Eg_I$ is $\rho^2|Eg'_I\circ\Phi|$,
and similarly for $J$. The inverse image of a ball of radius $a$
is covered by $O(1/\rho)$ balls of radius $Ca/\rho$.
Thus $\nu'$ has the same growth bound. Since $|\det\Phi|=\rho^6$,
its density is at most $(\rho T)^{-1}$. Apply Lemma \ref{le-2}
with $S=\rho T$ and use $2-5/p=1/q$ to obtain
\begin{equation}\label{eq-20}
 T^{1/q}\|B(Eg_I,Eg_J)\|_{L^p(d\nu_T)}
 \lesssim k(\rho T)e_{\max},\qquad
 k(s)=s^{1/q}\max(1,s)^{-\beta}.
\end{equation}
On the other hand, H\"older's inequality on $A_T(x)$ gives
\begin{equation}\label{eq-21}
 T^{1/q}\|B(Eg_I,Eg_J)\|_{L^p(d\nu_T)}
 \leq C_R e_{\min}.
\end{equation}
Indeed, bound the minimum by the extension of the smaller datum
and use
$$
 T^{p/q-1}\int_{A_T(x)}|Eg_I(x,t)|^p\,dt
 \leq\left(\int_{-R}^R |Eg_I(x,t)|^q\,dt\right)^{p/q}
$$
when $e_I=e_{\min}$ and $T<2R$. Integration over $[-R,R]^4$
gives \eqref{eq-21}.

For $j\geq1$ put
$$
 a_j^p=\sum_{\substack{I\sim J\\\ell(I)=\ell(J)=2^{-j}}}
                  e_{\min}^2 e_{\max}^{p-2},
 \qquad a_j=0\quad(j\leq0).
$$
We claim that
\begin{equation}\label{eq-22}
 \sum_{j\geq1}a_j^p\lesssim_p\|g\|_2^p .
\end{equation}
Here is a proof. Write $\omega=|g|^2\,d\xi$ and $s=p/2>1$.
Use the $3^4$ dyadic grids whose cubes at scale $2^k$ are
$$
 2^k\big([0,1)^4+m+(-1)^k b\big),\qquad m\in\Z^4,\quad
 b\in\{0,1/3,2/3\}^4 .
$$
For each fixed $b$ these cubes are nested across scales since
$3b\in\Z^4$. In each coordinate $I\cup J$ has span at most $4\rho$.
The three possible boundary grids at scale $16\rho$ are
$16\rho/3$ apart. Choosing $b$ coordinate by coordinate gives a
cube $Q$ of side length $16\rho$ containing both $I$ and $J$.
Its sixth generation descendants have side length $\rho/4$, so no
such descendant meets both cubes. Group the descendants meeting
$I$ and those meeting $J$ separately. Their respective masses are
at least $e_I^2$ and $e_J^2$. By superadditivity and
$(a+b)^s-a^s-b^s\gtrsim_s\min(a,b)\max(a,b)^{s-1}$ for $a,b\geq0$,
$$
 e_{\min}^2 e_{\max}^{p-2}
 \lesssim_p\omega(Q)^s-
        \sum_{Q'\in\ch^6(Q)}\omega(Q')^s .
$$
Each $Q$ is used boundedly many times. Sum the nonnegative differences
over the grids and group scales modulo six. The sums telescope and
are bounded by a constant times $\omega(\R^4)^s$, as claimed.

We now use \eqref{eq-18} with infinitely many generations.
The terminal term tends to zero since
$\|Eg_I\|_\infty\lesssim |I|^{1/2}\|g_I\|_2$.
For $T=2^l$, bound the maximum over pairs at each generation by the
$\ell^p$ norm. Taking the power $p-2$ of \eqref{eq-20} and the
power $2$ of \eqref{eq-21}, followed by the triangle inequality
over $j$, gives
$$
 T^{1/q}\|Eg\|_{L^p(d\nu_T)}
 \lesssim C_R^{2/p}\sum_{j\geq1}k(2^{l-j})^{1-2/p}a_j .
$$
Use \eqref{eq-12}, Young's inequality for sequences and
\eqref{eq-22} to get
$$
 \|F\|_{L_x^pL_t^q}
 \lesssim C_R^{2/p}
 \left(\sum_{l\in\Z}k(2^l)^{1-2/p}\right)\|g\|_2 .
$$
The series converges at $-\infty$ since $q<\infty$ and at $+\infty$
since $\beta>1/q$. Taking the supremum over $g$ gives
$C_R\lesssim_p C_R^{2/p}$. As $p>2$, the constants are uniformly
bounded. Monotone convergence as $R\to\infty$ proves \eqref{eq-19}.
A finite covering gives the same estimate on any fixed bounded
frequency set.

To sum over annuli for $q=\infty$ we shall use the following lemma.

\begin{lemma}\label{le-3}
Let $2\leq p_-<p<p_+\leq\infty$, let $s(v)=a+b/v$ with $b\ne0$
and let $h_j\geq0$ for $j\in\Z$. If
$$
 \|h_j\|_{L^{p_\pm}(\R^4)}
 \leq C 2^{j s(p_\pm)}d_j,\qquad d_j\geq0,
$$
then
\begin{equation}\label{eq-23}
 \left\|\sum_{j\in\Z}h_j\right\|_{L^p(\R^4)}
 \lesssim C\left(\sum_{j\in\Z}2^{2j s(p)}d_j^2\right)^{1/2}.
\end{equation}
\end{lemma}
\begin{proof}
We may suppose $b<0$, replacing $j$ by $-j$ and $s$ by $-s$ if
necessary. Let $a_-=s(p)-s(p_-)>0$, $a_+=s(p_+)-s(p)>0$ and
$$
 A_-(x)=\left(\sum_{j\in\Z}2^{2ja_-}h_j(x)^2\right)^{1/2},
 \qquad
 A_+(x)=\left(\sum_{j\in\Z}2^{-2ja_+}h_j(x)^2\right)^{1/2}.
$$
By Cauchy--Schwarz, splitting the sum at any $m\in\Z$ gives
$$
 \sum_{j\in\Z} h_j(x)
 \lesssim 2^{-ma_-} A_-(x)+2^{ma_+} A_+(x).
$$
Choose $m$ so that the two terms are comparable. This gives the
bound $C A_-^\theta A_+^{1-\theta}$ with
$\theta=a_+/(a_-+a_+)$, interpreting zero factors by a limit.
Since $1/p=\theta/p_-+(1-\theta)/p_+$, apply H\"older's inequality
in $x$. Minkowski's inequality in $L^{p_\pm/2}$ bounds both
$\|A_\pm\|_{p_\pm}$ by the right side of \eqref{eq-23}.
\end{proof}

We can now sum the frequency pieces and prove \eqref{eq-1}.
First let $\supp\widehat g\subset\{\xi:1/2\leq|\xi|\leq2\}$.
For the other end of the critical line we claim that
\begin{equation}\label{eq-24}
 \|e^{it\Delta}g\|_{L_x^{10/3}(\R^4;L_t^2(\R))}
 \lesssim\|g\|_2.
\end{equation}
Indeed, let $d\sigma$ denote surface measure on
$\mathbb S^3$. By polar coordinates and Plancherel's theorem in
$t$, with the substitution $\tau=\rho^2$,
$$
 \|e^{it\Delta}g(x)\|_{L_t^2(\R)}^2
 =C\int_{1/2}^2\left|\int_{\mathbb S^3}e^{i\rho x\cdot\omega}
                 \widehat g(\rho\omega)\,d\sigma(\omega)\right|^2
                  \rho^5\,d\rho .
$$
Minkowski's inequality followed by the Stein--Tomas restriction
theorem \cite{Tomas1975,Stein1993} on $\mathbb S^3$ bounds the
$L_x^{10/3}L_t^2$ norm by
$C(\int_{1/2}^2\|\widehat g(\rho\,\cdot)\|_{L^2(\mathbb S^3)}^2
 \rho^3\,d\rho)^{1/2}$. This proves \eqref{eq-24}.
Interpolating \eqref{eq-24} with \eqref{eq-19} at any one
$p\in(P,3)$ covers the rest of the critical line. For larger time
exponents convolve in $t$ with a fixed Schwartz function whose Fourier
transform is one on $[0,4]$ and use Young's inequality. For larger
spatial exponents do the same in $x$ with the Fourier cutoff equal to
one on $B^4(0,2)$ and apply Minkowski's inequality. Thus for unit annular data the global mixed norm
is bounded by $C_{p,q}\|g\|_2$ throughout \hyperref[fig-1]{the range shown in Figure~\ref*{fig-1}}.

Let $f=\sum_{j\in\Z}f_{2^j}$ be a smooth homogeneous dyadic
decomposition, initially a finite sum. With $s=s(p,q)$, scaling
$x$ by $2^j$ and $t$ by $2^{2j}$ gives
\begin{equation}\label{eq-25}
 \|e^{it\Delta}f_{2^j}\|_{L_x^p(\R^4;L_t^q(\R))}
 \lesssim 2^{js}\|f_{2^j}\|_2 .
\end{equation}
For $2\leq q<\infty$, at each fixed $x$ the time Fourier support
of $e^{it\Delta}f_{2^j}(x)$ lies in
$\{2^{2j-2}\leq\tau\leq2^{2j+2}\}$. By the Littlewood--Paley
inequality in $t$ and the triangle inequality in $L_x^{p/2}L_t^{q/2}$,
\begin{align*}
 \|e^{it\Delta}f\|_{L_x^pL_t^q}
 &\lesssim_q
 \left\|\left(\sum_{j\in\Z}|e^{it\Delta}f_{2^j}|^2\right)^{1/2}
                 \right\|_{L_x^pL_t^q}\\
 &\leq\left(\sum_{j\in\Z}\|e^{it\Delta}f_{2^j}\|_{L_x^pL_t^q}^2
                                 \right)^{1/2}
 \lesssim_{p,q}\|f\|_{\dot H^s}.
\end{align*}
This includes $p=\infty$. If $q=\infty$ and $P<p<\infty$, choose
$P<p_-<p<p_+<\infty$ and apply Lemma \ref{le-3} to
$h_j(x)=\sup_{t\in\R}|e^{it\Delta}f_{2^j}(x)|$ with
$s(v)=2-4/v$ and $d_j=\|f_{2^j}\|_2$. The required bounds at
$p_\pm$ follow from \eqref{eq-25}. This proves \eqref{eq-1} for finite
sums. Passage to the completion proves the assertion.

We turn to the necessary conditions. Throughout the following
examples, $e_1=(1,0,0,0)$ and $x=(x_1,x')$.
Suppose first that \eqref{eq-1} holds. For a fixed nonzero annular
datum $g$ let $g_\lambda(x)=\lambda^2g(\lambda x)$, $\lambda>0$.
Then
\begin{align*}
 \|e^{it\Delta}g_\lambda\|_{L_x^p(\R^4;L_t^q(\R))}
 &=\lambda^{2-4/p-2/q}\|e^{it\Delta}g\|_{L_x^p(\R^4;L_t^q(\R))},\\
 \|g_\lambda\|_{\dot H^s}&=\lambda^s\|g\|_{\dot H^s}.
\end{align*}
Taking $\lambda$ large and small requires $s=2-4/p-2/q$.

To see that $q\geq2$, choose $\widehat g$ smooth, nonnegative,
nonzero and supported in the unit annulus. There are constants
$c,\delta>0$ such that $|e^{it\Delta}g(x)|\geq c$ for
$|x|\leq\delta$ and $|t|\leq\delta$. For a large fixed $L$ set
$$
 g_M=\sum_{j=1}^M e^{-ijL\Delta}g .
$$
Uniformly for $|x|\leq\delta$, integration by parts gives
$|e^{it\Delta}g(x)|\leq C_A(1+|t|)^{-A}$ for each $A>0$.
The same decay holds for the inner products
$\langle e^{it\Delta}g,g\rangle_{\dot H^s}$ since the gradient of
$|\xi|^2$ does not vanish on the support. Thus
$\|g_M\|_{\dot H^s}\lesssim M^{1/2}$, whereas for $|x|\leq\delta$,
$|e^{it\Delta}g_M(x)|\geq c/2$ on each of the $M$ disjoint intervals
$|t-jL|\leq\delta$. Hence $M^{1/q}\lesssim M^{1/2}$ for all $M$.

The pair $(\infty,\infty)$ would require $s=2$. Take the datum
$h_M(x)=\sum_{j=1}^M g(4^j x)$ with $\widehat g$ smooth, nonnegative, nonzero and supported in a
sufficiently small ball about $e_1$. The annuli are disjoint and
$\|h_M\|_{\dot H^2}\sim M^{1/2}$. But $h_M(0)=Mg(0)$ and the
solution is continuous, a contradiction.

To prove $5/p+1/q\leq2$, take $\widehat g$ smooth, nonnegative and
supported in $B^4(0,1/10)$, with $g(0)>0$. Set $f_N(x)=e^{iNx_1}g(x)$.
Then
$$
 e^{it\Delta}f_N(x)=e^{i(Nx_1+N^2t)}(e^{it\Delta}g)(x+2Nte_1).
$$
Choose $0<c<1/4$ so small that $|e^{it\Delta}g(y)|\gtrsim1$ for
$|y|\leq 2c$ and $0\leq t\leq2c$. If $-2cN\leq x_1\leq-cN$ and
$|x'|\leq c$, the inequality $|x_1+2Nt|\leq c$ holds on an interval
of length $c/N$ in $[0,2c]$. The spatial set has volume comparable
to $N$. Consequently
$$
 N^{1/p-1/q}\lesssim \|e^{it\Delta}f_N\|_{L_x^pL_t^q}
 \lesssim\|f_N\|_{\dot H^s}\sim N^{2-4/p-2/q},
$$
as required.

Finally we verify \eqref{eq-3}. In \cite[Proposition 2.1]{DKWZ2020}
take $n=4$ and $1\leq m\leq4$. Their example at frequency $N$
has $L^2$ norm one after normalization and satisfies
$$
 \sup_{t\in\R}|e^{it\Delta}f_N(x)|
 \gtrsim N^{m/(2(m+1))+(4-m)/4}
$$
on a subset of $B^4(0,1)$ of measure comparable to $N^{-(4-m)/2}$.
One can approximate the data in $L^2$ on the same enlarged annulus,
since the extension then converges uniformly for fixed $N$.
On the other hand \eqref{eq-2} at frequency $N$ and \eqref{eq-1}
give the upper bound $C N^{2/q+s}=C N^{2-4/p}$ for the maximal
function in $L^p$. Comparing powers gives
$$
 \frac{m}{2(m+1)}+\frac{4-m}4-\frac{4-m}{2p}
 \leq 2-\frac4p,\qquad
 p\geq 2+\frac4{3+m+4/m}.
$$
Taking the maximum in $m$ completes the proof of Theorem~\ref{th-1}.

\begin{remark}
In the range \hyperref[fig-1]{shown in Figure~\ref*{fig-1}} put $s_0=s(p,q)$. If the right
side of \eqref{eq-1} is replaced by $\|f\|_{H^s}$, the estimate holds
exactly when $s\geq s_0\geq0$. Sufficiency follows from the comparison
of the Sobolev norms. Dilations of a fixed annular datum require
$s\geq s_0$ at high frequencies and $s_0\geq0$ at low frequencies.
For instance, $(p,q)=(10/3,2)$ has $s_0=-1/5$. The homogeneous
norm in Theorem \ref{th-1} is essential at this pair.
\end{remark}

\section{Wave packets and estimates for tangent directions}\label{sec-3}

Throughout this section and the next we assume that $\nu$ satisfies
\eqref{eq-7}. In particular,
$\nu(B^5(z,Cr))\lesssim_C r^4$ whenever $1\leq r\leq H$, since
$B^5(z,Cr)$ is covered by $O_C(1)$ balls of radius $r$.
In the notation of \cite{DL2025}, a cap
$\theta$ of radius $R^{-1/2}$ and center $\xi_\theta$ determines
the unit vector
$$
 G(\theta)=\frac{(-2\xi_\theta,1)}{|(-2\xi_\theta,1)|}.
$$
For $v\in\R^4$ the corresponding tube is
$$
 T_{\theta,v}=\{(x,t): |t|\leq BR,\quad
                    |x-v+2t\xi_\theta|\leq BR^{1/2}\}.
$$
Here $B$ is a fixed large constant. We use compactly supported
profiles, so a tube may be taken to have radius $BH$ throughout the
argument. When we restrict to a shorter time interval the profiles
will change. To allow for this, we work with the following class of sums.

Use $\ell$ to index the pairs $(\theta,v)$, writing
$\xi_\ell=\xi_\theta$, $b_\ell=v$ and $d_\ell=G(\theta)$. Set
$v_\xi=-2\xi$ and $\phi_\xi(x,t)=x\cdot\xi+t|\xi|^2$.
We consider finite sums
\begin{equation}\label{eq-26}
 F(x,t)=H^{-2}\sum_{\ell\in\LL} c_\ell e^{i\phi_{\xi_\ell}(x,t)}
 \psi_\ell\left(\frac{x-b_\ell-v_{\xi_\ell}t}H,\frac{t}{H^2}\right),
 \qquad \E(F)=\sum_{\ell\in\LL}|c_\ell|^2 .
\end{equation}
The frequencies $\xi_\ell$ belong to a fixed ball in $\R^4$.
Every unit ball in $\R^8$ contains a bounded number of the points
$(b_\ell/H,H\xi_\ell)$, counted with multiplicities. The functions
$\psi_\ell$ are supported where $|y|,|s|\leq B$ and
$\|\psi_\ell\|_{C^N}\leq1$. The integer $N$ will be chosen in terms of $\epsilon$.
The energy in \eqref{eq-26} always refers to the given representation.
Write $F_I$ for the sum over $\ell\in\LL$ with $\xi_\ell\in I$.

We shall prove that
\begin{equation}\label{eq-27}
 \|F\|_{L^{18/7}(d\nu)}\lesssim_\epsilon H^\epsilon T^{-1/18}\E(F)^{1/2}.
\end{equation}
To deduce \eqref{eq-8}, take a smooth partition of unity
$\sum_{\kappa\in\Z^4}\vartheta(H\xi-\kappa)=1$ and set
$\xi_\kappa=\kappa/H$. Expand
$$
 H^{-2}g(\xi_\kappa+\eta/H)\vartheta(\eta)
 =\sum_{j\in\Z^4}a_{\kappa,j}e^{-2\pi i j\cdot\eta/A}
$$
on a fixed cube of side length $A$ containing $\supp\vartheta$ in
its interior. Parseval's identity and bounded overlap give
$\sum_{\kappa,j\in\Z^4}|a_{\kappa,j}|^2\lesssim\|g\|_2^2$.
Choose $\widetilde\vartheta$ supported in the interior of the same
cube and equal to one on $\supp\vartheta$. Put
$$
 \Psi(y,s)=\int_{\R^4}
 e^{i(y\cdot\eta+s|\eta|^2)}\widetilde\vartheta(\eta)\,d\eta .
$$
Substituting the Fourier series yields
$$
 Eg(x,t)=H^{-2}\sum_{\kappa,j\in\Z^4}a_{\kappa,j}
 e^{i\phi_{\xi_\kappa}(x,t)}
 \Psi\left(\frac{x+2t\xi_\kappa}{H}-\frac{2\pi j}A,\frac t{H^2}\right).
$$
Multiply $\Psi(y,s)$ by a smooth partition of unity
$\sum_{k\in\Z^4}\chi(y-k)$ and a smooth cutoff $\chi_0(s)$ equal
to one on $[0,1]$. For each $k$ the new centers are
$H(2\pi j/A+k)$ and the new profile
$\chi(y)\chi_0(s)\Psi(y+k,s)$ has $C^N$ norm at most
$C_N(1+|k|)^{-10}$ by integration by parts. Absorb this constant into
the coefficients and sum \eqref{eq-27} over $k$. For smooth compactly supported
data only finitely many $\kappa$ occur and the Fourier series converge
absolutely. Thus one can first take finite sums and then apply
Fatou's lemma. For general $g$ the same conclusion follows by $L^2$
approximation, since extension from a fixed ball maps $L^2$ to
$L^\infty$.

We first estimate packet families whose frequencies
near each point lie close to an affine subspace. Fix $C_*$ sufficiently large compared with $B$ and the bound on the
velocities. For $z=(x,t)$ put
$$
 \LL(z)=\{\ell\in\LL:|x-b_\ell+2t\xi_\ell|\leq C_*H\}.
$$
Let $X$ be a Borel subset of $\{(x,t):|t|\leq BH^2\}$. We say that
the frequencies satisfy the $k$-plane condition on $X$ with constant
$\Lambda\geq1$ if for each $z\in X$ there exists an affine $k$-plane
$V_z\subset\R^4$ such that
\begin{equation}\label{eq-28}
 \dist(\xi_\ell,V_z)\leq \Lambda/H\qquad(\ell\in\LL(z)).
\end{equation}
The plane is allowed to vary with $z$. The use of enlarged tubes in
this definition will be important when the scale is changed.

\begin{proposition}\label{prop-1}
Suppose that $\nu$ satisfies \eqref{eq-7} and that \eqref{eq-28}
holds on $X$. For any $\epsilon>0$ we have
\begin{align}
 \|F\|_{L^3(X,d\nu)}
   &\lesssim_{\epsilon,\Lambda} H^{-1/3+\epsilon}\E(F)^{1/2}
                         &&\text{if }k=1,\label{eq-29}\\
 \|F\|_{L^{12/5}(X,d\nu)}
   &\lesssim_{\epsilon,\Lambda} H^{1/6+\epsilon}T^{-1/12}\E(F)^{1/2}
                         &&\text{if }k=2.\label{eq-30}
\end{align}
\end{proposition}
We prove Proposition \ref{prop-1} by combining weighted decoupling
with the multilinear Kakeya inequality. For every $\ell\in\LL$ and every frequency cube $I$ define
\begin{align*}
 w_\ell(x,t)&=\left(1+\frac{|x-b_\ell+2t\xi_\ell|}H+
                   \frac{|t|}{H^2}\right)^{-200},\\
 W_I(z)&=\sum_{\ell\in\LL:\,\xi_\ell\in I}|c_\ell|^2w_\ell(z).
\end{align*}
Write $W$ for the sum over the whole family. We have
\begin{equation}\label{eq-31}
 \int_{\R^5} W_I(z)\,dz\lesssim H^6\E(F_I),\qquad
 \int_{\R^5} W_I(z)\,d\nu(z)\lesssim H^5\E(F_I).
\end{equation}
The first inequality follows by a change of variables. For the second
one, a tube of length $O(H^2)$ and radius $O(H)$ is covered by $O(H)$
balls of radius $H$. Enlarging both dimensions by $2^j$ costs at most
$C2^{5j}$ in the covering number. The sum over $j\geq0$ converges by
the decay of $w_\ell$.

It suffices to work in a root cube of side length one. We omit cubes
of zero energy. If $I$ has center $\xi_I$ and side length $1/u$,
$1\leq u\leq H$, put
$$
 Y=(x+2t\xi_I)/u,\qquad s=t/u^2,\qquad
 d_I(z,z')=|Y-Y'|+|s-s'|.
$$
After removing $e^{i\phi_{\xi_I}}$, the phase of a packet in $I$
becomes $Y\cdot\eta_\ell+s|\eta_\ell|^2$, where
$\eta_\ell=u(\xi_\ell-\xi_I)$. Derivatives of fixed order in $(Y,s)$
of the profiles are bounded since the coefficients are $O(u/H)$
or $O(u^2/H^2)$. We shall also use the elementary estimate
\begin{equation}\label{eq-32}
 |G_I(z)|\lesssim H^{-2}(1+H/u)^2 W_I(z)^{1/2}
\end{equation}
for a subsum or any of the finitely many differentiated sums below.
Indeed $H I$ meets $O((1+H/u)^4)$ unit frequency cubes. For each one,
the support condition at $z$ leaves a bounded number of centers
$b_\ell/H$, by the multiplicity assumption and $|t|\leq BH^2$.
Cauchy--Schwarz proves \eqref{eq-32}.

Following the weighted decoupling argument of An, Li and Wang
\cite{ALW}, choose a large dyadic integer $K$ and divide every
frequency cube into $K^4$ half-open children of equal size. Stop at
the first generation for which
\begin{equation}\label{eq-33}
 H/u\leq K^4(1+\Lambda)H^{4\eta},
\end{equation}
where $\eta>0$ is small. Let $\ch(I)$ be the set of nonempty children.
For $J$ in the tree, let $\mathcal F_J$ consist of $\partial_z^\alpha F_J$,
$|\alpha|\leq3$. In particular, the order of differentiation does
not grow with the generation.

For an internal cube $I$ let $\mathcal T(I)$ consist of the triples
$\beta$ of distinct children whose centers in the coordinates
$\eta=u(\xi-\xi_I)$ do not all lie within $C_0/K$ of any affine line.
Here $C_0$ is a sufficiently large absolute constant. Set
\begin{align*}
 A_I G(z)&=\sup_{z'\in\R^5}
       \frac{|G(z')|}{(1+d_I(z,z')/K^2)^{B_1}},\\
 b_\beta(z)&=\min_{J\in\beta}\max_{G\in\mathcal F_J} A_I G(z),
 & w_\beta(z)&=\min_{J\in\beta}W_J(z).
\end{align*}
We use the parent $I$ of $\beta$ in these definitions. Define $P_I$
starting with the last generation by
$$
 P_I=\begin{cases}
 H^{-2}W_I,& I\text{ a terminal cube},\\[2pt]
 \displaystyle\sum_{J\in\ch(I)}P_J+
 \sum_{\beta\in\mathcal T(I)}w_\beta^{1/2}b_\beta,&\text{otherwise}.
 \end{cases}
$$
Denote the root weight by $P$, and write $u_I$ for the reciprocal of
the side length of $I$. Put
\begin{equation}\label{eq-34}
 M=H^{-1/3}W+\sum_{I\ {\rm internal}}\sum_{\beta\in\mathcal T(I)}
 u_I^{-1/3}w_\beta,\qquad
 S=\sum_{I\ {\rm internal}}\sum_{\beta\in\mathcal T(I)}
 u_I\frac{b_\beta^4}{w_\beta}.
\end{equation}
Until the end of this section, $M$ denotes this weight. Expanding
the recursion and applying H\"older's inequality gives
\begin{equation}\label{eq-35}
 P\leq H^{-2}W+M^{3/4}S^{1/4}.
\end{equation}
In fact the product of $(u_I^{-1/3}w_\beta)^{3/4}$ and
$(u_I b_\beta^4/w_\beta)^{1/4}$ is $w_\beta^{1/2}b_\beta$.

\begin{lemma}\label{le-4}
Under the assumptions of Proposition \ref{prop-1}, for any $\sigma>0$
the parameters can be chosen so that, for $k=1$,
\begin{equation}\label{eq-36}
 \int_X\frac{|F(z)|^6}{W(z)^2}\,d\nu(z)
 \lesssim_{\sigma,\Lambda} T^{-1}H^{-6+\sigma}\E(F).
\end{equation}
For $k=2$ we have
\begin{equation}\label{eq-37}
 T\int_X\frac{|F(z)|^6}{P(z)^2}\,d\nu(z)+
 \int_X S(z)\,d\nu(z)\lesssim_{\sigma,\Lambda} H^{-2+\sigma}\E(F).
\end{equation}
\end{lemma}

\begin{proof}
We first work with Lebesgue measure and pass to $\nu$ at the end
of the proof. Let
$$
 \chi_I(z)=(1+\dist_{d_I}(z,X)/K^2)^{-B_0},\qquad
 D_q(I;G)=\int_{\R^5}\chi_I(z)\frac{|G(z)|^q}{V_I(z)^{q/2-1}}\,dz .
$$
We use $(q,V)=(6,W)$ for $k=1$ and $(4,W),(6,P)$ for $k=2$.
For a child $J$ of $I$, $d_J\leq C d_I/K$ and hence $\chi_I\leq\chi_J$.
For every descendant $J$ of an internal cube $I$, including $I$,
\begin{equation}\label{eq-38}
 V_J(z')\lesssim (1+d_I(z,z')/K^2)^{B_1+200} V_J(z).
\end{equation}
Indeed the change of the spatial argument in $w_\ell$ is at most
$C(u_I/H)d_I(z,z')$, and the change of the time argument is at most
$(u_I/H)^2d_I(z,z')$. Use the reverse of \eqref{eq-33} at $I$.
For $A_{I'}$ use the triangle inequality and $d_{I'}\lesssim d_I$
for every descendant $I'$. Expanding $P_J$ as a sum over all its
descendants proves \eqref{eq-38} with a constant independent of the depth.

Tile the $(Y,s)$ space for $I$ by cubes $Q$ of side length $K^2$,
and denote their centers in the original variables by $z_Q$.
Consider first cubes with $\dist_{d_I}(z_Q,X)\leq2K^2H^\eta$.
A child is called active if a packet in it meets $Q$ on its support.
Choose one $z_0\in X$ within $3K^2H^\eta$ of $z_Q$ in $d_I$.
For any packet meeting $Q$, the change of $x+2t\xi_\ell$ between
a point of intersection and $z_0$ is at most $CK^2H^\eta u_I$.
By \eqref{eq-33} at the first terminal generation this is less than
$(C_*-B)H$ for every internal $I$. Thus all the packets meeting $Q$
belong to $\LL(z_0)$. The active children lie within $O(K^{-1})$ of
one $k$-plane in the normalized frequency variables.

When $V=W$ retain every active child. When $V=P$, put
$b_*=\max_{\beta\in\mathcal T(I)} b_\beta(z_Q)$. Retain only active children for which
$\max_{G\in\mathcal F_J}A_I G(z_Q)>b_*$. The retained set
$\mathcal J_Q$ contains no triple in $\mathcal T(I)$ and therefore
lies within $O(K^{-1})$ of a line. To see this, take two centers
at maximal distance. For any third center its distance to their
line is the shortest altitude of the triangle. The triangle fits
in a strip of width $2C_0/K$ after orthogonal projection onto its
plane, so this altitude is at most $2C_0/K$.

Fix a multi-index $|\alpha|\leq3$ and set
$G_J=\partial_z^\alpha F_J$ for every node $J$, so that
$G_I=\sum_{J\in\ch(I)}G_J$. The discarded part of this sum on $Q$
is bounded by $C_K b_*$. If $b_*>0$ take a maximizing triple $\beta$. Since
$P_I(z_Q)\geq w_\beta(z_Q)^{1/2} b_*$, the sixth power of the
discarded sum divided by $P_I(z)^2$ is bounded by
$C_K b_\beta(z)^4/w_\beta(z)$ on $Q$, by \eqref{eq-38} and the
corresponding comparisons for $b_\beta,w_\beta$.

We give details of the frequency support needed to decouple the
retained sum. Smoothly cut off the Fourier transform of each profile
at radius $2H^\eta$ in its own variables and denote the resulting
fields by $\widetilde G_J$. In the $I$ coordinates, an offset
$(\alpha,\tau)$ in the Fourier transform of a profile changes the
frequency on the paraboloid to
$$
 \left(\eta_\ell+\frac{u_I}H\alpha,\
 |\eta_\ell|^2+2\frac{u_I}H\eta_\ell\cdot\alpha+
                      \frac{u_I^2}{H^2}\tau\right).
$$
Hence the modulation is $(u_I/H)^2(\tau-|\alpha|^2)$.
The spatial shift and modulation are $O(K^{-1})$ and $O(K^{-2})$,
respectively. Let $d=1$ for $q=6$ and $d=2$ for $q=4$.
By a rotation and a bounded Galilean change of variables we may write
the spatial frequencies as $(\zeta,\zeta^\perp)$ with
$|\zeta^\perp|\lesssim K^{-1}$. The projected frequencies
$(\zeta,\tau')$ satisfy $|\tau'-|\zeta|^2|\lesssim K^{-2}$.

Multiply by a Schwartz cutoff bounded below on $Q$, with Fourier
support of radius $cK^{-2}$ in the normalized variables. Freeze the
other spatial variables. Each projected cap of width $O(K^{-1})$
meets only a bounded number of children since the discarded frequency
coordinates have width $O(K^{-1})$. Using finitely many translated
grids of comparable mesh and separating overlapping caps into boundedly
many classes, we may apply Bourgain--Demeter decoupling
\cite[Theorem 1.1]{BD2015} at $q=2(d+2)/d$. Minkowski's inequality in
the remaining variables gives, for every $\delta>0$,
\begin{equation}\label{eq-39}
 \left\|\sum_{J\in\mathcal J_Q}\widetilde G_J\right\|_{L^q(Q)}
 \leq C_\delta K^\delta
 \left(\sum_{J\in\mathcal J_Q}
 \|\widetilde G_J\|_{L^q(w_Q\,dz)}^2\right)^{1/2},
 \quad w_Q(z)=(1+d_I(z,z_Q)/K^2)^{-B_2}.
\end{equation}
The Jacobian is the same on both sides. Here $C_\delta$ may depend
on $B_2$ but is independent of $K$.

Let $b=q/2-1$. Since $\sum_{J\in\ch(I)}V_J\leq V_I$, H\"older's
inequality gives
$$
 \frac{(\sum_{J\in\mathcal J_Q}a_J^2)^{q/2}}{V_I(z_Q)^b}
 \leq\sum_{J\in\mathcal J_Q}\frac{a_J^q}{V_J(z_Q)^b}.
$$
Taking $B_2>B_0+2(B_1+200)+20$, we obtain from \eqref{eq-38}
$$
 \sum_Q\frac{\chi_I(z_Q)w_Q(z)}{V_J(z_Q)^b}
 \lesssim\frac{\chi_J(z)}{V_J(z)^b}
$$
by summing over the lattice of all cubes $Q$ in the $I$ coordinates.

Before iterating the decoupling estimate we remove the Fourier
cutoff. For any fixed $A>0$, the error for each profile is at most
$C_AH^{-A}(1+|y|+|s|)^{-400}$, by integration by parts, provided
$N$ is large enough in terms of $A$ and $\eta$. Cauchy--Schwarz
and summation over the centers bound the error in a subsum by
$C_AH^{-A}H^{-2}(1+H/u_I)^2 W_I^{1/2}$. Here the decay replaces
compact support in the proof of \eqref{eq-32}. Since $V_I\geq H^{-2}W_I$,
\eqref{eq-31} shows that restoring the original fields on both sides
of \eqref{eq-39} costs at most $C_KH^{-40}\E(F_I)$ after integration
and summation over $Q$. For cubes far from $X$ we use
$\chi_I\lesssim H^{-\eta B_0}$ and \eqref{eq-32}, taking $\eta B_0>100$.

Consequently we have the recursive inequality
\begin{align}
 D_q(I;G_I)&\leq C_\delta K^{q\delta}
 \sum_{J\in\ch(I)} D_q(J;G_J)+C_KH^{-40}\E(F_I)\notag\\
 &\quad+C_K\ind_{\{V=P\}}\sum_{\beta\in\mathcal T(I)}
 \int_{\R^5}\chi_I(z)\frac{b_\beta(z)^4}{w_\beta(z)}\,dz .
 \label{eq-40}
\end{align}
At a terminal cube, \eqref{eq-32} and \eqref{eq-31} bound $D_q(I;G_I)$
by $C(1+H/u_I)^{12}\E(F_I)$ times the following factors,
$$
 \begin{array}{c|ccc}
 (q,V)&(6,W)&(4,W)&(6,P)\\ \hline
 & H^{-12}H^6=H^{-6}&H^{-8}H^6=H^{-2}&H^{-12}H^4H^6=H^{-2}.
 \end{array}
$$
We may assume $0<\sigma<1$. Choose $48\eta<\sigma/20$, then $B_0$
as above, $B_1>10(B_0+210)$ and finally $B_2$. Choose $\delta$
and then $K$ so that $C_\delta K^{6\delta}\leq K^{\sigma/20}$.
There are at most $1+\log_K H$ generations. The sum of the energies
at any generation equals the original energy. Iterating \eqref{eq-40}
with $V=W$ proves the first two bounds in the table with loss at
most $C_{\sigma,\Lambda}H^{\sigma/4}$, starting at any node. The same proof
applies to a fixed differentiated field of the type in \eqref{eq-32}.

It remains to estimate the sum over triples in \eqref{eq-40}.
Choosing a child with $W_J(z)=w_\beta(z)$ gives
$$
 \frac{b_\beta(z)^4}{w_\beta(z)}
 \leq\sum_{J\in\beta}\sum_{G\in\mathcal F_J}\frac{(A_I G(z))^4}{W_J(z)}.
$$
Remove the central phase of $I$ and use $W^{3,4}\hookrightarrow L^\infty$
on unit cubes in $(Y,s)$. Denote the resulting derivatives, with the
phase restored, by $G^{[\alpha]}$. We get
$$
 \int_{\R^5}\chi_I(z)\frac{(A_I G(z))^4}{W_J(z)}\,dz
 \lesssim_K\sum_{|\alpha|\leq3}\int_{\R^5}\chi_J(z)
                  \frac{|G^{[\alpha]}(z)|^4}{W_J(z)}\,dz .
$$
Indeed a cube at distance $l$ contributes a factor at most
$C_K(1+l)^{-4B_1}$, whereas moving the two weights costs at most
$C(1+l)^{B_0+200}$. The factors from the changes of variables cancel.
In the coordinates of $I$ both $\eta_\ell$ and the coefficients
of the derivatives on the packet profile are bounded. Hence each
$G^{[\alpha]}$ is a sum of the same form as $G$, with at most
three additional derivatives on the profiles and bounded factors
on the coefficients. The fourth power estimate just proved applies
at $J$ to this fixed sum without any further differentiation. Summing at a fixed generation gives
\begin{equation}\label{eq-41}
 \sum_{I:\,u_I=K^j}\sum_{\beta\in\mathcal T(I)}
 \int_{\R^5}\chi_I(z)\frac{b_\beta(z)^4}{w_\beta(z)}\,dz
 \lesssim_{\sigma,\Lambda,K}H^{-2+\sigma/4}\E(F).
\end{equation}
In \eqref{eq-40} each triple has one factor $C_K$, and all its ancestors
together cost at most $C_K H^{\sigma/20}$. Summing the generations
proves the sixth power bound with denominator $P^2$ for Lebesgue measure.

Finally a unit cube in the $I$ coordinates has volume $u_I^6$ and
can be covered by $O(u_I)$ balls of radius $Cu_I$ in the original
variables. Its $\nu$-measure is at most $Cu_I^5$ by \eqref{eq-7}.
On a cube meeting $X$, $\chi_I\gtrsim1$ and $b_\beta,w_\beta$ are
comparable to their values at the center. Thus the ratio of mass to
volume cancels the factor $u_I$ in $S$. Summing \eqref{eq-41}
proves the bound for $S$. For the sixth powers we use ordinary unit
cubes and $W^{3,6}\hookrightarrow L^\infty$ on each cube. Their
$\nu$-masses are $O(T^{-1})$, and the required derivatives are
already in the root list. The weights are comparable throughout each
cube, also when the root is terminal. This proves \eqref{eq-36}
and \eqref{eq-37}.
\end{proof}

We next apply Lemma \ref{le-4} to two families of packets. For $i=1,2$,
let $F_i$ be the sum in \eqref{eq-26} over $\LL_i$, with $\E(F_i)\leq1$.
Assume that the packet frequencies satisfy
\[
 \inf_{\substack{\ell_1\in\LL_1\\ \ell_2\in\LL_2}}
 |\xi_{\ell_1}-\xi_{\ell_2}|\geq c_0>0.
\]
Each family may first
be restricted to one root cube. For several roots we use
$\min(\sum_i a_i,\sum_j b_j)\leq\sum_{i,j}\min(a_i,b_j)$ for
nonnegative numbers. We use subscripts $1,2$ for the corresponding
weights and put $\lambda_\ell(z)=|c_\ell|^2w_\ell(z)$.
The following form of multilinear Kakeya allows us to keep the angle
inside the sum. For $2\leq l\leq3$ let
\begin{equation}\label{eq-42}
 \mathcal K_l(z)=
 \sum_{\ell_1\in\LL_1,\ldots,\ell_l\in\LL_l}
 |d_{\ell_1}\wedge\cdots\wedge d_{\ell_l}|
 \prod_{a=1}^l\lambda_{\ell_a}(z),
\end{equation}
where each $\LL_a$ is a packet family of energy at most one.
The families may be repeated.

\begin{lemma}\label{le-5}
For $2\leq l\leq3$,
$$
 \int_{\R^5}\mathcal K_l(z)^{1/(l-1)}\,d\nu(z)\lesssim H^4.
$$
\end{lemma}
\begin{proof}
All weights are comparable on each cube of side length $H$.
By \eqref{eq-7}, it suffices to bound the Lebesgue integral by
$CH^5$. Majorize $w_\ell$ by the sum of $C2^{-200j}$ times the
indicator functions of the infinite tubes of radii $2^jH$, $j\geq0$,
about its axis. For a fixed choice of radii enlarge all of them to
the largest one, say $2^aH$. Theorem 1 of Carbery and Valdimarsson
\cite{CV}, after dilation by $2^aH$, bounds the integral for these
indicators by
$$
 C(2^aH)^5\left(\prod_{i=1}^l
                 \sum_{\ell\in\LL_i}|c_\ell|^2\right)^{1/(l-1)} .
$$
Subadditivity of the power $1/(l-1)$ and the decay of the coefficients
give the lemma.
\end{proof}

\begin{lemma}\label{le-6}
On $X_i=\{z\in X:W_i(z)\leq W_{3-i}(z)\}$ we have
\begin{equation}\label{eq-43}
 \int_{X_i}W_i(z)^2\,d\nu(z)\lesssim_{c_0}H^4,\qquad
 \int_{X_i}M_i(z)^{3/2}\,d\nu(z)\lesssim_{\sigma,c_0,K}H^{4+\sigma}
\end{equation}
for every $\sigma>0$.
\end{lemma}
\begin{proof}
The first assertion follows from $W_i^2\leq W_1 W_2$ on $X_i$,
separation of the frequencies and Lemma \ref{le-5} with $l=2$.
For the second one take the three families $i,3-i,i$ in
\eqref{eq-42}. At a fixed point $z$ and a fixed scale $u$ set
$$
 m_i(u,z)=\inf_{L}
 \sum_{\substack{\ell\in\LL_i\\\dist(\xi_\ell,L)>1/u}}\lambda_\ell(z),
$$
where $L$ ranges over all affine lines in $\R^4$.
For each pair $\ell_1\in\LL_i$, $\ell_2\in\LL_{3-i}$, let $L$ be
the line through their two frequencies. By taking the minors
involving the time coordinate,
$$
 |d_{\ell_1}\wedge d_{\ell_2}\wedge d_{\ell_3}|
 \gtrsim |\xi_{\ell_2}-\xi_{\ell_1}|\dist(\xi_{\ell_3},L).
$$
Consequently on $X_i$,
\begin{equation}\label{eq-44}
 \mathcal K_3(z)\gtrsim_{c_0} u^{-1} W_i(z)^2 m_i(u,z).
\end{equation}
For the triples in \eqref{eq-34} the relevant distance is $1/(Ku)$.
For every line $L$ and every $\beta\in\mathcal T(I)$, $u_I=u$,
at least one child in $\beta$ lies entirely outside the
$1/(Ku)$-neighborhood of $L$. The minimum $w_\beta$ is no larger
than its weight. The parents at this generation are disjoint and
each child occurs at most $C_K$ times. Taking the infimum over $L$,
we obtain
$$
 \sum_{I:\,u_I=u}\sum_{\beta\in\mathcal T(I)}w_\beta(z)
 \lesssim_K m_i(Ku,z).
$$
Using $m_i(Ku,z)\leq W_i(z)$ and \eqref{eq-44} at scale $Ku$ gives
$$
 (u^{-1/3}m_i(Ku,z))^{3/2}
 \leq u^{-1/2}W_i(z)m_i(Ku,z)^{1/2}
 \lesssim_{K,c_0}\mathcal K_3(z)^{1/2}.
$$
Lemma \ref{le-5} controls its integral by $C_{K,c_0}H^4$. The terminal
term is bounded by
$$
 H^{-1/2}\int_{X_i} W_i^{3/2}\,d\nu
 \leq H^{-1/2}\left(\int_{X_i}W_i^2\,d\nu\right)^{1/2}
              \left(\int_{X_i}W_i\,d\nu\right)^{1/2}\lesssim H^4
$$
by \eqref{eq-31}. Minkowski's inequality in $L^{3/2}$ costs at most
$C(1+\log H)$ in the norm. This proves \eqref{eq-43}.
\end{proof}

\begin{lemma}\label{le-7}
Suppose that each family separately
satisfies \eqref{eq-28} on $X$. Then
\begin{align}
 \|B(F_1,F_2)\|_{L^3(X,d\nu)}
 &\lesssim_{\epsilon,\Lambda,c_0} H^{-1/3+\epsilon}T^{-1/6} &&(k=1),\label{eq-45}\\
 \|B(F_1,F_2)\|_{L^{12/5}(X,d\nu)}
 &\lesssim_{\epsilon,\Lambda,c_0} H^{1/6+\epsilon}T^{-1/6} &&(k=2).\label{eq-46}
\end{align}
\end{lemma}
\begin{proof}
For $k=1$, \eqref{eq-36} and \eqref{eq-43} give
$$
 \|B(F_1,F_2)\|_{L^3(X_i,d\nu)}
 \leq\left(\int_{X_i}\frac{|F_i|^6}{W_i^2}\,d\nu\right)^{1/6}
     \left(\int_{X_i}W_i^2\,d\nu\right)^{1/6}
 \lesssim T^{-1/6}H^{-1/3+\sigma/6}.
$$
For $k=2$ we estimate the two terms in \eqref{eq-35} separately.
By \eqref{eq-31}, \eqref{eq-43} and \eqref{eq-37},
\begin{align*}
 H^{-8/3}\int_{X_i}W_i^{4/3}\,d\nu
 &\leq H^{-8/3}\left(\int_{X_i}W_i\,d\nu\right)^{2/3}
             \left(\int_{X_i}W_i^2\,d\nu\right)^{1/3}\lesssim H^2,\\
 \int_{X_i}M_i S_i^{1/3}\,d\nu
 &\leq\left(\int_{X_i}M_i^{3/2}\,d\nu\right)^{2/3}
      \left(\int_{X_i}S_i\,d\nu\right)^{1/3}\lesssim H^{2+\sigma}.
\end{align*}
Thus $\int_{X_i}P_i^{4/3}\,d\nu\lesssim H^{2+\sigma}$ and
$$
 \|B(F_1,F_2)\|_{L^{12/5}(X_i,d\nu)}
 \leq\left(\int_{X_i}\frac{|F_i|^6}{P_i^2}\,d\nu\right)^{1/6}
     \left(\int_{X_i}P_i^{4/3}\,d\nu\right)^{1/4}
 \lesssim T^{-1/6} H^{(-2+\sigma)/6+(2+\sigma)/4}.
$$
Taking $\sigma$ small and using $X=X_1\cup X_2$ proves the lemma.
\end{proof}

\begin{proof}[Proof of Proposition \ref{prop-1}]
It suffices to consider a unit frequency cube. Apply \eqref{eq-18}
to the sums $F_I$ with $j_0=\lfloor\log_2H\rfloor$.
Use the map $\Phi$ from Section~\ref{sec-2} with $\rho=\theta=2^{-j}$
and set
$$
 H'=\theta H,\qquad \nu'=\theta^5\Phi_\#\nu .
$$
The new frequencies and centers are $(\xi_\ell-\xi_I)/\theta$ and
$\theta b_\ell$. We have $|F_I|=\theta^2|F'_I\circ\Phi|$, and
similarly for $J$. The two new families have fixed separation and
bounded frequencies. The energy and multiplicity bounds are preserved.
Indeed, writing $(x',t')=\Phi(x,t)$, we have
$$
 x'-\theta b_\ell+2t'\frac{\xi_\ell-\xi_I}{\theta}
 =\theta(x-b_\ell+2t\xi_\ell).
$$
Thus the incident packets correspond exactly, and the plane
$(V_z-\xi_I)/\theta$ gives \eqref{eq-28} with tolerance
$\Lambda/H'$ on $\Phi(X)$.
For $1\leq\rho\leq H'$ the inverse image of a $\rho$-ball is covered
by $O(\theta^{-1})$ balls of radius $C\rho/\theta$. The inverse image
of a unit ball can also be covered by $O(\theta^{-6})$ unit balls.
Thus \eqref{eq-7} holds for $\nu'$ with $T'=\max(1,\theta T)$.

After normalizing the energies, the factor in \eqref{eq-46}
becomes
\begin{align*}
 \theta^{2-5(5/12)}(\theta H)^{1/6+\epsilon}\max(1,\theta T)^{-1/6}
 &\leq H^{1/6+\epsilon}T^{-1/12}
       \min\{(\theta T)^{1/12},(\theta T)^{-1/12}\}.
\end{align*}
The sum in $\theta$ is geometric on either side of $\theta T=1$.
For \eqref{eq-45} use
$\theta^{2-5/3}(\theta H)^{-1/3+\epsilon}\leq H^{-1/3+\epsilon}$
and absorb the logarithm into an arbitrarily small power of $H$.
At each scale, bound the maximum by the $\ell^p$ norm over pairs.
One may use $(\E(F_I)+\E(F_J))^{1/2}$ to normalize both energies.
Each cube occurs in boundedly many pairs and
$(\sum_I\E(F_I)^{p/2})^{1/p}\leq\E(F)^{1/2}$.

Finally each terminal frequency cube has side length between $1/H$
and $2/H$, so only a bounded number of its packets contribute at a
given point. A packet has support of $\nu$-mass at most
$C\min(H^5,H^6/T)$, by covering with $H$-balls or unit balls.
Consequently
$$
 \|S_{j_0}\|_{L^p(d\nu)}
 \lesssim H^{-2}\min(H^5,H^6/T)^{1/p}\E(F)^{1/2}.
$$
For $p=3$ take $H^5$. For $p=12/5$ use
$H^5\min(1,H/T)\leq H^5(H/T)^{1/5}$. This proves both estimates.
\end{proof}

\section{Proof of Theorem \ref{th-2}}\label{sec-4}
It suffices to prove \eqref{eq-27}. We use polynomial partitioning
to reduce this estimate to the two cases of Proposition \ref{prop-1}.
For this purpose we keep track of the normals acquired
at each partition. A point can
be close to several zero sets without having a nearby common zero.
We therefore allow a different point on each zero set.

Let $0\leq c\leq3$, let $e_1,\ldots,e_c$ be orthonormal vectors in
$\R^4$, and let $P_1,\ldots,P_c$ be real polynomials on $\R^5$ of
degree at most $d$. The notation $P_i$ in this section is independent
of the weights in \eqref{eq-35}. We say that $(F,X)$ satisfies
$c$ normal conditions with constants $d,\Lambda$, $\Lambda\geq20$, if for each
$z=(x,t)\in X$ and $1\leq i\leq c$ there exists $|a_i(z)|\leq C_*H$
such that $z_i=z-(a_i(z)e_i,0)$ satisfies
\begin{equation}\label{eq-47}
 \begin{aligned}
 &P_i(z_i)=0,\qquad \nabla_x P_i(z_i)\ne0,\qquad
 n_i(z_i)=\nabla_xP_i(z_i)/|\nabla_x P_i(z_i)|,\\
 &\min_{\pm}|n_i(z_i)\pm e_i|\leq10^{-3},\\
 &|(\partial_t-2\xi_\ell\cdot\nabla_x)P_i(z_i)|
 \leq (\Lambda/H)|\nabla_xP_i(z_i)|\qquad(\ell\in\LL(z)).
 \end{aligned}
\end{equation}
When $c=0$ the condition is empty. The roots in the $e_i$ direction
are simple at the points in \eqref{eq-47}, so we can choose $a_i$
measurably by ordering the roots and taking the first admissible one.
Restrictions of the family and the set preserve these conditions.
The matrix with rows $n_i(z_i)$ has smallest singular value bounded
below. Solving the $c$ affine equations in $\xi$ obtained from the
last line of \eqref{eq-47} with right side zero gives the
$(4-c)$-plane condition with constant $C\Lambda$.

We shall use the following elementary consequence of semialgebraic
selection. Bounded complexity means that the numbers of variables,
defining polynomials and their degrees are bounded.

\begin{lemma}\label{le-8}
Let $\mathcal A\subset\R^k\times[-C,C]^b$ be semialgebraic of bounded
complexity. Suppose that $G(w,r)$ is a polynomial map into $\R^k$
of bounded degree and throughout $\mathcal A$,
$$
 G(w,r)=0,\qquad D_wG\text{ is invertible},\qquad
 \|(D_wG)^{-1}D_rG\|\leq C'.
$$
Then the projection of $\mathcal A$ onto $\R^k$ is covered by a
bounded number of unit balls, uniformly in the coefficients.
\end{lemma}
\begin{proof}
Fix a coordinate $w_i=v$. On its projection select the remaining
coordinates semialgebraically. The projection splits into finitely
many points and intervals on which the selection $(w(v),r(v))$
is $C^1$ and every $r_j(v)$ is monotone. The number of pieces is
uniform. Indeed, take all coefficients as parameters, make the
selection for the whole family and apply uniform finiteness to the
exceptional points and the boundaries of the derivative sign sets.
We use the selection, monotonicity and decomposition results in
\cite[Theorems 2.1, 2.9, 2.10, 3.1 and Corollary 6.5]{Coste}.
Differentiating gives $1\leq|w'(v)|\leq C'|r'(v)|$. On any such
interval $I$,
$$
 |I|\leq C'\sum_{j=1}^b\int_I|r_j'(v)|\,dv\leq 2bCC'.
$$
Take products of these covers for all the coordinates.
\end{proof}

\begin{lemma}\label{le-9}
Suppose that \eqref{eq-47} holds and $1\leq h\leq H/(C\Lambda)$ for a
sufficiently large absolute constant $C$. Fix $t_0$ and put
$$
 X_j=\{z\in X:|t-t_0|\leq h^2,\ j_i h\leq a_i(z)<(j_i+1)h,\
                    1\leq i\leq c\},\qquad j\in\Z^c.
$$
With time origin $t_0$, the restriction of $F$ to $X_j$ equals a
sum $F^{(j)}$ of the form \eqref{eq-26} at scale $h$ satisfying
the same number of normal conditions with the same $d,\Lambda$. Moreover
\begin{equation}\label{eq-48}
 \sum_{j\in\Z^c}\E(F^{(j)})\lesssim_{d,\Lambda,N}\E(F),\qquad
 \sup_{j\in\Z^c}\E(F^{(j)})\lesssim_{d,\Lambda,N}(h/H)^c\E(F).
\end{equation}
The constants are independent of $h/H$. For $c=0$ there is only one set.
\end{lemma}
\begin{proof}
We adapt the decomposition in \cite[Lemma 8.1]{ALW}. We give the
details for several normals, since the gain for a single $X_j$
will be needed twice in the induction.

Write $\delta=h/H$. We may assume $|t_0|\leq(B+1)H^2$.
Divide frequency space into cubes $I$ of side length $1/h$ and
choose an actual frequency $\zeta_I$ in each nonempty cube.
Take smooth compactly supported cutoffs with
$\sum_{k\in\Z^4}\chi(u-k)=1$ and $\chi_0=1$ on $[-1,1]$.
For $y\in h\Z^4$ write
\begin{align*}
 t&=t_0+h^2s,\qquad x=y-2\zeta_Ih^2s+hu,\\
 A_{I,y}(u,s)&=h^2e^{-i\phi_{\zeta_I}(x,t)}
                F_I(x,t)\chi(u)\chi_0(s).
\end{align*}
Set $c'_{I,y}=\|A_{I,y}\|_{C^N}$ and take $A_{I,y}/c'_{I,y}$ as
the new profile, omitting zero terms. A constant phase accounts for
the time translation. The new centers lie in $h\Z^4$ with one
frequency per cube, so the multiplicity has an absolute bound.
We fix the original bound large enough to include this lattice.
For $X_j$ keep only the new packets whose closed support tubes meet
$X_j$. The partition of unity gives equality on $X_j$.

Group $y$ into spatial cubes $Q$ of side length $H$. Write
$y_\ell=b_\ell-2t_0\xi_\ell$ and
$$
 \LL_{I,Q}=\{\ell\in\LL:\xi_\ell\in I,\ y_\ell\in Q^+\},\qquad
 e_{I,Q}=\sum_{\ell\in\LL_{I,Q}}|c_\ell|^2 ,
$$
where $Q^+$ is a fixed enlargement. All terms contributing to
$A_{I,y}$ for $y\in Q$ belong to $\LL_{I,Q}$ by the support of the
profiles and $|2\xi_\ell-2\zeta_I|\leq4/h$. If a new packet is
incident at $z\in X_j$, then for every $\ell\in\LL_{I,Q}$,
$$
 |x-b_\ell+2t\xi_\ell|\leq C_Q H+(C_*+4)h\leq C_*H .
$$
Here $C_Q$ depends only on $B$ and the dimension. We choose
$C_*>4C_Q+100$ before fixing $C$. Thus all the old frequencies in
$\LL_{I,Q}$ satisfy \eqref{eq-47} at the same point $z$.
For the representative $\zeta_I$ use $\Lambda/H+4/h\leq \Lambda/h$.
In the new time variable $t'=t-t_0$ the polynomials are
$P_i(x-j_i h e_i,t'+t_0)$ and the shifts
are $a_i(z)-j_i h$. This proves the normal conditions at scale $h$.

We claim that each new coefficient $c'_{I,y}$ occurs in only
boundedly many of the sums $F^{(j)}$. For $y_0\in\R^4$ put
$$
 \widetilde P_i(u,s)=P_i(y_0-2\zeta_Ih^2s+hu,t_0+h^2s).
$$
At the points corresponding to $z_i$ in \eqref{eq-47}, the bound
$|2\xi_\ell-2\zeta_I|\leq4/h$ and the chain rule give
\begin{equation}\label{eq-49}
 |\partial_s\widetilde P_i|\leq(h\Lambda/H+4)|\nabla_u\widetilde P_i|
 \leq5|\nabla_u\widetilde P_i|.
\end{equation}
Fix $(I,y)$ and choose $y_0=y$. At an intersection of its support
tube with $X_j$ the old point $z_i$ has coordinates
$(-w e_i+r,s)$, where $w=a_i(z)/h$, $|r|\leq B$ and $|s|\leq1$.
Consider all solutions to $\widetilde P_i(-w e_i+r,s)=0$ satisfying
\eqref{eq-49} and the spatial normal conditions. The derivative in
$w$ has modulus at least $|\nabla_u\widetilde P_i|/2$, and all other
derivatives are bounded by $C|\nabla_u\widetilde P_i|$. Lemma \ref{le-8}
shows that $\lfloor w\rfloor$ has boundedly many possible values.
Taking the product over $i$ bounds the multiplicity of $c'_{I,y}$
among all $X_j$ by a constant depending only on $d$.

For the second inequality in \eqref{eq-48} we also need to control
the distribution of the centers in a single layer. For fixed $I,Q,j$ let $Y_{I,Q,j}$ be the retained centers in
$Q\cap h\Z^4$ and let $\mathcal Y_{I,Q,j}$ be the union of balls of
radius $C_Bh$ around them, where $C_B$ is a fixed support constant.
If $Y_{I,Q,j}$ is nonempty, choose a point of $X_j$ in the support
tube of one of these packets. Denote the original normals at the
corresponding zeros by $n_i^0$ and put
$V=\operatorname{span}(n_1^0,\ldots,n_c^0)$. We claim that
\begin{equation}\label{eq-50}
 \sup_{y_0\in\R^4}\operatorname{vol}_c
 ((y_0+V)\cap\mathcal Y_{I,Q,j})\lesssim_d h^c .
\end{equation}
Take an isometry $U_0:\R^c\to V$. If $y_0+hU_0 w$ belongs to the
section, it lies within $C_Bh$ of a retained center. At an intersection
for that center the old zeros satisfy
$$
 G_i=\widetilde P_i(U_0w-j_i e_i+r_i,s_i)=0,\qquad
 |r_i|\leq C_B+B+1,\quad |s_i|\leq1,\quad 1\leq i\leq c .
$$
Impose also \eqref{eq-49} and the spatial normal conditions.
Divide each row of the derivative matrix by its spatial gradient
length. The rows for $w$ are the coordinates of the projections of
the unit normals onto $V$. Both sets of normals are within $10^{-3}$
of the same orthonormal frame up to signs. Hence the normalized
matrix has smallest singular value at least $1/2$. All remaining
normalized derivatives are bounded by \eqref{eq-49}. Lemma \ref{le-8}
bounds the volume of the $w$ projection. Rescaling proves \eqref{eq-50}.
In both applications we used a larger semialgebraic set whose
description involves only the displayed polynomial conditions. Its
complexity is independent of $X$ and of the number of packets.

At the intersection used to define $V$, every old frequency in
$\LL_{I,Q}$ satisfies the same equations up to the errors in
\eqref{eq-47}. Subtraction gives, for any fixed $\xi_*$ in this family,
\begin{equation}\label{eq-51}
 |\operatorname{proj}_V(\xi_\ell-\xi_*)|\lesssim \Lambda/H
                              \qquad(\ell\in\LL_{I,Q}).
\end{equation}
In particular the subspace in \eqref{eq-50} is precisely a
subspace in which the frequencies have width $O(\Lambda/H)$.

We now estimate the sum of $|c'_{I,y}|^2$ over the retained centers.
The derivatives in $(u,s)$ of the phase difference are
$h(\xi_\ell-\zeta_I)$ and $h^2|\xi_\ell-\zeta_I|^2$. Both are bounded.
Each derivative on the old profile gives a factor $O(\delta)$ since
$h^2|2\zeta_I-2\xi_\ell|/H\lesssim\delta$. The shear
$(b_\ell/H,H\xi_\ell)\mapsto(y_\ell/H,H\xi_\ell)$ and its inverse
have bounded norm. Thus $\#\LL_{I,Q}\lesssim\delta^{-4}$.
For terms with at least five derivatives on an old profile,
the prefactor in $A_{I,y}$ is $h^2H^{-2}=\delta^2$ and the
derivatives contribute at most $C_N\delta^5$. Cauchy--Schwarz
in $\ell$ therefore gives the bound
$C_N\delta^7(\#\LL_{I,Q})^{1/2}e_{I,Q}^{1/2}
\lesssim_N\delta^5e_{I,Q}^{1/2}$ per center. The square sum over $O(\delta^{-4})$ centers is at most
$C_N\delta^6 e_{I,Q}$.

In the other terms remove the cutoffs and their derivatives, and
apply $W^{3,2}\hookrightarrow L^\infty$ on a fixed box in $(u,s)$.
Only a fixed finite list of sums of the form
$$
 G(x,t)=H^{-2}\sum_{\ell\in\LL_{I,Q}}a_\ell c_\ell e^{i\phi_{\xi_\ell}(x,t)}
 (\partial^\alpha\psi_\ell)
 \left(\frac{x-b_\ell+2t\xi_\ell}H,\frac t{H^2}\right),
 \qquad |\alpha|\leq7,\quad |a_\ell|\leq C_N ,
$$
is needed. The coefficients come from the phase differences and the
linear changes of variables, so are independent of $y,j$.
For $Y\subset Q\cap h\Z^4$ let $\mathcal Y$ be the corresponding
union of $C_Bh$-balls. Bounded overlap yields
\begin{align}
 \sum_{y\in Y}|c'_{I,y}|^2
 &\lesssim_N \delta^6 e_{I,Q}+h^{-2}\sum_G
 \int_{|t-t_0|\leq C_Bh^2}
 \int_{\mathcal Y-2\zeta_I(t-t_0)}|G(x,t)|^2\,dx\,dt .
 \label{eq-52}
\end{align}
The factor $h^{-2}$ is $h^4h^{-6}$ from the squared amplitude and
the Jacobian.

For every fixed $t$, \eqref{eq-51} implies
\begin{equation}\label{eq-53}
 \sum_{|\alpha|\leq c+1}H^{2|\alpha|}
 \int_{\R^4}|\partial_V^\alpha(e^{-ix\cdot\xi_*}G(x,t))|^2\,dx
 \lesssim_{\Lambda,N}e_{I,Q}.
\end{equation}
Here $\partial_V$ denotes derivatives in an orthonormal basis of $V$.
The normalized derivatives on the phases cost $O(\Lambda)$ each. After
removing the coefficients the inner product of two terms is bounded
by $C_{\Lambda,N}(1+H|\xi_\ell-\xi_{\ell'}|)^{-10}$ by integration by parts.
Each unit cube of $H\xi$ contains only boundedly many indices with
$y_\ell\in Q^+$. Schur's test gives \eqref{eq-53}. This requires only
$N\geq7+(c+1)+10$ in this step.

For $Y=Y_{I,Q,j}$ apply the inequality
$$
 \sup_{v\in V}|g(v)|^2\lesssim H^{-c}
 \sum_{|\alpha|\leq c+1}H^{2|\alpha|}
                      \int_V|\partial^\alpha g(v)|^2\,dv
$$
to the demodulated field on each translate of $V$.
By \eqref{eq-50}, \eqref{eq-53} and Fubini's theorem, the spatial
integral in \eqref{eq-52} is at most $C\delta^c e_{I,Q}$. Translation
does not change the section bound. The time integral cancels $h^{-2}$.
When we sum over $j$, each coefficient occurs only boundedly many
times, as proved above. We can therefore apply \eqref{eq-52} to all
centers and use the full space $L^2$ bound without derivatives.
This also treats $c=0$. Finally sum over $I,Q$, using bounded overlap
of the cubes $Q^+$. This proves \eqref{eq-48}. The new profiles have
the same $C^N$ bound at every step.
\end{proof}

We now choose the polynomial partition. Let $\pi$ project the
spatial coordinates orthogonally onto
$\operatorname{span}(e_1,\ldots,e_c)^\perp$ and leave time unchanged.
Write $m=5-c$ and use the coordinates $y=(y',t)$ on the projected
space $\R^m$. We first explain how to choose the next normal, including
at singular points of the partitioning hypersurface.

\begin{lemma}\label{le-10}
Fix $D,C_w,V_0$. Given a nonzero real polynomial $P$ on $\R^m$ of
degree at most $D$, one can choose boundedly many auxiliary polynomials
of degree at most $D$ and a finite set of spatial unit vectors such
that every $y$ with $\dist(y,Z(P))\leq C_wH$ satisfies at least one
of the following alternatives.
\begin{enumerate}[(i)]
\item An auxiliary polynomial has a regular zero within distance $H$
of $y$ at which the full unit normal $n$ satisfies
$|n\cdot(v,1)|\geq1/2$ for all $|v|\leq V_0$.
\item For one of the chosen vectors $e$ and some $|a|\leq H$, an
auxiliary polynomial vanishes at $y-(ae,0)$ with nonzero spatial
gradient and spatial unit normal within $10^{-3}$ of $e$ or $-e$.
\end{enumerate}
The number of choices is independent of $H$ and the coefficients of $P$.
\end{lemma}
\begin{proof}
Write $v_\alpha(y)=H^{|\alpha|}\partial^\alpha P(y)/\alpha!$ for
$|\alpha|\leq D$. Then $P(y+Hu)=\sum_{|\alpha|\leq D}v_\alpha(y)u^\alpha$.
After division by the Euclidean length of its coefficient vector,
this polynomial belongs to the compact family of polynomials with
coefficient norm one and a zero in $\overline{B^m(0,C_w)}$.
None of these polynomials is constant.

Choose a largest coefficient in modulus, say $v_\beta(y)$.
For some $\alpha$ the quotient
$$
 g(u)=v_\alpha(y+Hu)/v_\beta(y+Hu)
$$
has gradient at zero bounded below in modulus by a uniform positive
constant. Indeed, if all such gradients vanish, each derivative
of the translated coefficient vector at zero is a multiple of
the vector itself. Each partial derivative of the polynomial would
then be a constant multiple of the polynomial. Comparison of degrees
forces all partial derivatives to vanish. Compactness and the finite
number of choices of $\beta$ give uniformity. On a fixed small ball
the normalized denominator stays away from zero and the second
derivatives of $g$ are uniformly bounded.

Take $0<\gamma_0<1/(20(1+V_0))$. If the spatial part of the unit
gradient of $g$ at zero has length less than $2\gamma_0$, shrink the
ball so that the full unit gradient has scalar product of modulus
at least $1/2$ with every $(v,1)$ in (i). Use the line through zero
in the gradient direction. Otherwise choose $e$ from a fixed
$10^{-4}$-net on the spatial unit sphere close to the normalized
spatial gradient, and use the line in direction $(e,0)$. Shrink
the ball so that the spatial unit gradient varies by at most $10^{-4}$.
In either case the directional derivative is bounded below by a
positive constant on a segment of fixed length centered at zero.
Since $|g(0)|\leq1$, a sufficiently fine fixed mesh in $[-2,2]$
contains a value $\lambda$ attained on this segment with $|u|\leq1$.
Use all nonzero polynomials $v_\alpha-\lambda v_\beta$ for the finite
choices of $\alpha,\beta,\lambda$. At the selected zero the normal
is parallel to the gradient of the quotient. This proves the lemma.
\end{proof}

\begin{lemma}\label{le-11}
Let $\rho\geq H$ and let $\ell$ be a line of unit direction $v$
in $\R^m$. For any polynomial $Q$ of bounded degree the set
$$
 \{y:Q(y)=0,\ \dist(y,\ell)\leq C_1H,\
 |v\cdot\nabla Q(y)|>(H/\rho)|\nabla Q(y)|\}
$$
is covered by a bounded number of balls of radius $C\rho$,
independently of $\rho/H$.
\end{lemma}
\begin{proof}
Write $y=y_0+\rho wv+Hr$, where $y_0\in\ell$, $r\perp v$ and
$|r|\leq C_1$. The derivative in $w$ has modulus greater than
$H|\nabla Q|$ and the other derivatives have norm at most
$H|\nabla Q|$. Apply Lemma \ref{le-8} with $k=1$.
\end{proof}

We now formulate the estimate with $c$ normal conditions.
For $2\leq p<\infty$, $0\leq y\leq1/p$ and $\gamma\in\R$, denote
by $\mathcal P_m(p,\gamma,y)$ the assertion that under $c=5-m$
normal conditions and \eqref{eq-7} at scale $R=H^2$, for each fixed $d,\Lambda$ and each $\epsilon>0$,
\begin{equation}\label{eq-54}
 \|F\|_{L^p(X,d\nu)}\leq C_{\epsilon,d,\Lambda}H^{\gamma+\epsilon}T^{-y}\E(F)^{1/2}.
\end{equation}
The number of derivatives $N$ is taken sufficiently large depending
on $\epsilon$ and the exponents, independently of $d,\Lambda$. Here $\gamma$ is the exponent of the
tube radius $H$, so the corresponding power of $R$ is $\gamma/2$.

\begin{proposition}\label{prop-2}
Let $3\leq m\leq5$ and $a=1/2-1/p$. Suppose that
$\mathcal P_{m-1}(p,\gamma,y)$ holds. If
\begin{equation}\label{eq-55}
 \kappa_m=\frac mp-\frac{m-1}2\leq\frac{\gamma+ca}2,\qquad
 \gamma+ca\geq0 ,
\end{equation}
then $\mathcal P_m(p,\gamma,y)$ holds.
\end{proposition}
\begin{proof}
Fix $d,\Lambda,\epsilon$, normalize $\E(F)=1$ and use the assertion at $m-1$
with loss $\epsilon/2$. Denote the induction constant at $m$ by $A$.
For $1\leq H\leq H_0$ divide space--time into cubes of side length
$H^2$. In each cube retain only packets meeting it. By \eqref{eq-32}
and the unit ball bound, the norm on a cube is bounded by
$C_{H_0}T^{-1/p}$ times the square root of the retained energy.
Each packet meets boundedly many cubes. Since $p\geq2$ and $y\leq1/p$,
the estimate follows for bounded $H$. We choose $H_0$ below and
use the induction hypothesis at scales at most $H/2$.

Put $d\omega=\ind_X|F|^p\,d\nu$ and $J=\omega(X)>0$.
Convolve $\pi_\#\omega$ with a nonnegative smooth function of integral
one supported on the ball of radius $H$. Apply polynomial partitioning
\cite[Theorem 5.5]{Guth} to this density. The partitioning polynomials
have total degree $O_m(D)$ and each sign cell has mass at most
$CD^{-m}J$. Denote their product by $P$ and set
$$
 \mathcal W=\{z\in X:\dist(\pi z,Z(P))\leq C_wH\},\qquad C_w>B+2 .
$$
Away from $\mathcal W$, translation by any vector in the support of
the smoothing function preserves all signs. The original mass
outside $\mathcal W$ in each cell is therefore at most $CD^{-m}J$.

First suppose that $\omega(X\setminus\mathcal W)\geq J/2$.
Intersect the inverse images of the sign cells outside $\mathcal W$
with a grid of cubes of side length $H^2/D$ in $\R^5$. Denote the
resulting pieces by $U$ and the energy of packets whose support tubes
meet $U$ by $e_U$. We claim that
\begin{equation}\label{eq-56}
 \sum_U e_U\lesssim D .
\end{equation}
For a fixed tube the signs at an intersection agree with those on
its projected axis at the same time. If a factor vanishes identically
on the axis, the tube does not meet the complement of the wall.
Otherwise there are $O(D)$ zeros on the line. The original axis
also crosses only $O(D)$ grid hyperplanes during the time interval
of length $O(H^2)$. Split time at the union of these two sets of
crossings. On each subinterval the signs are fixed and the tube
meets boundedly many neighboring cubes since $H\gg D$. Axes contained
in a grid face require just the adjacent cubes. This proves
\eqref{eq-56}.

Discard pieces with $e_U>C'D^{1-m}$. By \eqref{eq-56} there are
at most $CD^m/C'$ such pieces, so their total mass is at most $J/4$
if $C'$ is large. The remaining pieces satisfy
$$
 \sum_{U\ {\rm retained}}e_U^{p/2}
 \leq (C'D^{1-m})^{p/2-1}\sum_Ue_U\lesssim D^{p\kappa_m}.
$$
On each such piece keep its contributing packets and apply
Lemma \ref{le-9} at $h=H/\sqrt D$. The translated measure satisfies
\eqref{eq-7} up to $h$ with the same $T$. If $e_{U,j}$ are the
new energies, then
\begin{equation}\label{eq-57}
 \left(\sum_{j\in\Z^c} e_{U,j}^{p/2}\right)^{1/p}
 \leq(\sup_j e_{U,j})^{1/2-1/p}
          \left(\sum_{j\in\Z^c}e_{U,j}\right)^{1/p}
 \lesssim_{d,\Lambda,N}(h/H)^{ca}e_U^{1/2}.
\end{equation}
The retained pieces have mass at least $J/4$. Applying the induction
hypothesis at scale $h$ on each set and summing the $p$th powers gives
\begin{equation}\label{eq-58}
 J^{1/p}\leq C_{d,\Lambda,N,p}A H^{\gamma+\epsilon}T^{-y}
                    D^{\kappa_m-(\gamma+ca+\epsilon)/2}.
\end{equation}
By \eqref{eq-55}, choose $D$ large enough for Lemma \ref{le-9}
and for $C_{d,\Lambda,N,p}D^{-\epsilon/2}\leq1/4$. The constant here is
independent of the auxiliary polynomials used below.

Suppose now that $\omega(\mathcal W)\geq J/2$. Apply Lemma \ref{le-10}
to $P$ with the fixed velocity bound and call the resulting
family $\mathcal Q$. Let $\rho=H^2/L$, where $L$ will be fixed after
$D$, and take $H\gg L$. Cover the wall by balls $B_j$ of radius
$\rho$ with centers separated by at least a fixed multiple of $\rho$.
Retain on $B_j$ the packets whose supports meet it.
Write $B_j^\pi=\pi(B_j)$. A packet belongs to $F_j^{\rm tr}$ if
some $Q\in\mathcal Q$ has a regular zero in $2B_j^\pi$ within
$(C_*+2)H$ of the projected axis and the absolute scalar product
of the full unit normal there with the unit direction of the
projected axis exceeds $H/\rho$. Put all the remaining packets in
$F_j^{\rm tan}$. Thus $F=F_j^{\rm tr}+F_j^{\rm tan}$ on $B_j$.

For a fixed packet Lemma \ref{le-11} covers the relevant zeros by
$O_D(1)$ balls of radius $O(\rho)$ in the projected space. Since
$\pi$ preserves time, for each such ball the corresponding original
centers have time coordinates in an interval of length $O(\rho)$.
The original balls meet the same tube, which has bounded velocity.
Their centers therefore lie in a ball of radius $O(\rho)$ in $\R^5$.
By separation of the centers,
$$
 \sum_j\E(F_j^{\rm tr})\lesssim_D 1
$$
with a constant independent of $L$. Apply Lemma \ref{le-9} at
$h=H/\sqrt L$ and use \eqref{eq-57}. The induction hypothesis gives
\begin{equation}\label{eq-59}
 \left(\sum_j\|F_j^{\rm tr}\|_{L^p(X\cap B_j,d\nu)}^p\right)^{1/p}
 \leq C_{d,\Lambda,N,p,D} A H^{\gamma+\epsilon}T^{-y}
                                 L^{-(\gamma+ca+\epsilon)/2}.
\end{equation}
By the second inequality in \eqref{eq-55}, choose $L$ large enough
to make the coefficient of $A H^{\gamma+\epsilon}T^{-y}$ at most $1/8$.

It remains to estimate the tangential packets. Fix
$z\in\mathcal W\cap B_j$ where $F_j^{\rm tan}(z)\ne0$.
Every incident packet of this family has projected axis within
$C_*H$ of $\pi z$ at time $t$. Thus at every regular auxiliary zero
within $H$ of $\pi z$ the scalar product of the two unit vectors
in the transverse test has modulus at most $H/\rho=L/H$ for all
these packets. Indeed each such zero is in $2B_j^\pi$ and within
$(C_*+2)H$ of each projected axis. Since $H\gg L$, alternative (i)
of Lemma \ref{le-10} is impossible. Choose $Q,e,a$ from alternative
(ii). Lift $e$ to a spatial unit vector orthogonal to $e_1,\ldots,e_c$
and put $P_{c+1}=Q\circ\pi$.

At the chosen zero at least one incident packet with projected
velocity $v'$ gives
$$
 |\partial_tQ+v'\cdot\nabla_{y'}Q|
 \leq(1+|v'|^2)^{1/2}(L/H)|\nabla Q|.
$$
Absorbing the term $O(L/H)|\partial_tQ|$ gives
$|\partial_tQ|\lesssim|\nabla_{y'}Q|$. Using the same inequality
for every incident packet now gives \eqref{eq-47} for the new
normal with $\Lambda'=C(\Lambda+L)$. The old conditions persist on the subfamily.
Split the set according to the finitely many choices of $Q,e$,
ordering the admissible roots as before.

Use $\mathcal P_{m-1}(p,\gamma,y)$ on each set with loss $\epsilon/2$.
The new degree and tolerance bounds depend only on the fixed parameters.
A packet meets $O(L)$ balls, so $\sum_j\E(F_j^{\rm tan})^{p/2}
\lesssim_L1$. We obtain
\begin{equation}\label{eq-60}
 \left(\sum_j\|F_j^{\rm tan}\|_{L^p(\mathcal W\cap B_j,d\nu)}^p\right)^{1/p}
 \leq C_{d,\Lambda,N,p,D,L,\epsilon}H^{\gamma+\epsilon/2}T^{-y}.
\end{equation}
The wall has at least half the mass, so $J^{1/p}$ is bounded by
$2^{1/p}$ times the sum of the right sides of \eqref{eq-59} and
\eqref{eq-60}. Fix $H_0$ for the preceding geometric requirements
and then take $A$ large enough for the bounded scales and
\eqref{eq-60}. Together with \eqref{eq-58} this completes the
induction. The order $N$ can be fixed in advance since Lemma \ref{le-9}
preserves this order and the degree and tolerance bounds
in the normal conditions affect only the constants.
\end{proof}

\begin{proof}[Conclusion of the proof of Theorem~\ref{th-2}]
We prove \eqref{eq-27}. Three normal
conditions imply the line condition, so \eqref{eq-29} gives
$\mathcal P_2(3,-1/3,0)$. Proposition \ref{prop-2} then gives
$\mathcal P_3(3,-1/3,0)$. Under the same two normal conditions
\eqref{eq-30} gives $\mathcal P_3(12/5,1/6,1/12)$. H\"older's
inequality for the same function on the same set yields
\begin{align*}
 \|F\|_{L^{18/7}(X,d\nu)}
 &\leq\|F\|_{L^3(X,d\nu)}^{1/3}
       \|F\|_{L^{12/5}(X,d\nu)}^{2/3}\\
 &\lesssim_{\epsilon,d,\Lambda}
 (H^{-1/3+\epsilon})^{1/3}(H^{1/6+\epsilon}T^{-1/12})^{2/3}\E(F)^{1/2}\\
 &=H^\epsilon T^{-1/18}\E(F)^{1/2}.
\end{align*}
This is $\mathcal P_3(18/7,0,1/18)$. We apply Proposition \ref{prop-2}
twice more. For clarity, the parameters in the three applications are
$$
 \begin{array}{c|ccccc|cc}
 m&c&p&a&\gamma&y&\kappa_m&(\gamma+ca)/2\\ \hline
 3&2&3&1/6&-1/3&0&0&0\\
 4&1&18/7&1/9&0&1/18&1/18&1/18\\
 5&0&18/7&1/9&0&1/18&-1/18&0 .
 \end{array}
$$
All satisfy \eqref{eq-55}. At $m=5$ there are no normal conditions.
This proves \eqref{eq-27}, and the expansion in Section \ref{sec-3}
gives \eqref{eq-8}. In the first two rows the cellular inequality
in \eqref{eq-55} is an equality. Our choice of $D$ in \eqref{eq-58}
uses $\epsilon>0$ in both rows.
\end{proof}

\medskip
\noindent\textbf{Statement on the use of AI.}
We used GPT 6.3 Astra to help derive parts of the proofs and check
calculations and arguments. The model also assisted with language
polishing and editing. We take full responsibility for the mathematical
content of this paper.

\end{document}